\documentclass[12pt]{amsart}
\usepackage{ amsmath, amsthm, amsfonts, amssymb, color}
\usepackage{mathrsfs}
\usepackage{amsfonts, amsmath}
\usepackage{amsmath,amstext,amsthm,amssymb,amsxtra}
\usepackage{txfonts} 
\usepackage[colorlinks, urlcolor=blue, citecolor=blue,pagebackref, linkcolor=red,hypertexnames=false]{hyperref}
\allowdisplaybreaks
\usepackage{pgf,tikz}
\usepackage{caption}

\makeatletter
\@namedef{subjclassname@2020}{\textup{2020} Mathematics Subject Classification}
\makeatother

\usetikzlibrary{patterns,arrows}
\newtheorem{theorem}{Theorem}[section]
\newtheorem{proposition}[theorem]{Proposition}
\newtheorem{lemma}[theorem]{Lemma}
\newtheorem{corollary}[theorem]{Corollary}

\newcommand\RR{\mathbb{R}}

\def\RN {\mathbb{R}^n}

\newcommand{\supp}{\operatorname{supp}}

\renewcommand{\P}{\mathcal{P}}

\newcommand\ZZ{\mathbb{Z}}

\newcommand{\disappear}[1]

\numberwithin{equation}{section}

\numberwithin{equation}{section}

\newcommand{\RH}{\mathrm{RH}}
\newcommand{\1}{\mathbf 1}

\newcommand{\Sp}{\mathcal S}

\newcommand{\Be}{\begin{equation}}
	\newcommand{\Ee}{\end{equation}}

\begin{document}
	\baselineskip 16pt

	\title[Bochner-Riesz means  associated with elliptic operators]{ Bochner-Riesz means  associated with elliptic operators:  weighted and sparse bounds}
	\author[Xixi Lin and Lixin Yan]{Xixi Lin and  Lixin Yan}

	\address{Xixi Lin, College of Mathematics and Informatics,  South China Agricultural University,
		Guangzhou, 510642, P.R. China}
	\email{linxixi@scau.edu.cn}

	\address{Lixin Yan, Department of Mathematics, Sun Yat-sen University, Guangzhou, 510275, P.R. China}
	\email{mcsylx@mail.sysu.edu.cn}

	\date{\today}

	\maketitle
	
	\begin{abstract}
 	In this article,  we   establish  sparse domination results for Bochner-Riesz
		means  for   elliptic-type   self-adjoint operators   on $L^2(X)$    satisfying the finite-speed propagation property  for the associated wave operator
		and   the restriction-type estimates. The sparse bounds immediately imply
		weighted norm inequalities for  Bochner-Riesz means    for the elliptic operators.
		These results apply to a broad class of operators including    the Schr\"odinger operators  with inverse square potentials on ${\mathbb R^n}$, scattering operators on $\RR^3$ and Schr\"odinger operators on asymptotically conic manifolds.

	\end{abstract}

	\vspace{2 em}
	\section{Introduction}\label{sec:1}
	
	\subsection{ Classical Bochner-Riesz means on ${\mathbb R^n}$}
	Convergence of the Bochner-Riesz means  on
	Lebesgue $L^p$ spaces is among  the most classical problems in harmonic analysis.    The Bochner-Riesz means on
	$\RN$  are  defined by,  for $\delta\ge 0$ and $R>0$,
	\begin{eqnarray}\label{ee0}
		\widehat{S^{\delta}_Rf}(\xi)
		=\left(1-{|\xi|^2\over R^2}\right)_+^{\delta} \widehat{f}(\xi),  \quad \forall{\xi \in \RN}.
	\end{eqnarray}
	For simplicity, we will often write  $S^{\delta}$  in place of $S^{\delta}_1$. Here $(x)_+=\max\{0,x\}$ for $x\in \mathbb R$ and $\widehat{f}\,$ denotes the Fourier  transform
	of $f$.
	The problem of characterizing  the  optimal range of $\delta$ for which $S^\delta$  is  bounded  on $L^p(\RN)$
	is known as  the  Bochner-Riesz conjecture.
	It  has been  conjectured that, for $n\geq2$ and $1\le p \le \infty $ with $p\neq 2$, $S_{R}^\delta $ is bounded on $L^p(\mathbb R^n)$ if and only if
	\begin{equation}
		\label{sharp}
		\delta> \delta_n(p)=\max \left\{ n \left|{1\over p}-{1\over 2} \right|-{1\over 2}, 0 \right\}.
	\end{equation}
	We refer the reader to  \cite{DY},  Stein's monograph  \cite[Chapter IX]{St2}  and Tao \cite{Ta3} for historical background and  further discussion of
	the Bochner-Riesz conjecture. Herz \cite{He} established the classical necessary  condition $\delta>n \left|{1\over p}-{1\over 2} \right|-{1\over 2}$.
For $n\geq 2$ and $p\neq2$, the case $\delta=0$ is excluded by Fefferman's ball multiplier theorem.
Carleson and Sj\"olin \cite{CS} proved the conjecture  when $n=2$.  Afterward substantial progress has been
	made \cite{BoGu, ghi, GOWWZ, tvv}, but the conjecture still remains open for $n\geq3$.
More recently, OpenAI \cite{OpenAI1} proposed a proof of  the three-dimensional Bochner-Riesz conjecture, and its subsequent preprint \cite{OpenAI2}  presented a proof of Sogge's local smoothing conjecture for the Euclidean wave equation in all dimensions $n\geq 2$,  yielding the corresponding  Bochner-Riesz bounds.

	The study of sparse bounds for the Bochner-Riesz means was initiated in 2017 by Benea, Bernicot and Luque   \cite{BBL2017}, which yields   weighted estimates for  the Bochner-Riesz means  in the category of Muckenhoupt weights.
	Let us recall the notion of a sparse bound.
	A collection $\Sp$ of dyadic cubes is said to be sparse if for every cube $Q\in \mathcal{S}$,
	$$\sum_{P\in Ch_\mathcal{S}(Q)}\mu(P)\leq \frac12\mu(Q),$$
	where $ Ch_\mathcal{S}(Q)$ denotes the collection of maximal dyadic cubes in $\mathcal{S}$ that are strictly contained in $Q$.
	The corresponding $(p,q)$ positive bilinear sparse bound for a linear operator $T$ is an estimate
	\begin{equation}\label{eq:sparse-form}
		|\langle Tf,g\rangle|
		\leq C\sum_{Q\in\mathcal{S}}
		\Big(\fint_{Q} |f|^{p}\,d\mu\Big)^{\frac1p}
		\Big(\fint_{Q} |g|^{q}\,d\mu\Big)^{\frac1q}\mu(Q),
	\end{equation}
	where $\mu$ is the measure, and $C$ is independent of the test functions and $\mathcal{S}$ may depend on $f,g$.
	
	Let $p_0\in (1,2)$ and let $p_1$ be given by
	$$
	p_1=2\left({3\over 2}-{1\over p_0}\right)\in (1,2).
	$$
	Let $\widetilde{\delta}(p_1)$ be  the infimum of the positive   $\delta $ for which
	$$
	S^{\delta}: L^{p_1}\to L^{p_1}.
	$$
	We know that ${\widetilde{\delta}(p_1)}\geq { {\delta}_n(p_1)}=\max\big\{ n|{1\over p_1}-{1\over 2}|-{1\over 2}, 0\big\}$. Equality for every $p_1\in(1,2)$ is equivalent to the Bochner-Riesz conjecture.
	Write
	\begin{align}\label{BBLeq}
		& \bar{\delta}_n(p_0) =\widetilde{\delta}(p_1) +\frac{n-1}{2}\left(\frac{1}{p_0}-\frac12\right).
	\end{align}
	In \cite[Theorem 3]{BBL2017},  Benea, Bernicot and Luque  showed that the  Bochner-Riesz means
	can be controlled  by the following  sparse bilinear form.

	\medskip
	\noindent{\bf Theorem A.} {\it
		For any $1 < p_0 < 2$,  any $\delta > \bar{\delta}_n(p_0)$, and any compactly supported  functions $f,g$, there exists a  sparse collection $\mathcal{S}$ such that
		$$
		|\langle S^\delta(f), g \rangle|
		\leq C
		\sum_{Q\in\mathcal{S}}
		\Big(\fint_{6Q} |f|^{p_0}\,dx\Big)^{\frac1{p_0}}
		\Big(\fint_{6Q} |g|^{2}\,dx\Big)^{\frac12}|Q|.
		$$
	}

	The above
	sparse bounds immediately  imply weighted estimates for  the Bochner-Riesz means  in the category of Muckenhoupt weights (see \cite[Theorem 14]{BBL2017}).
	We refer to \cite{Ca1985, SS1992, CS2000, DF1986, DMOS2008, CDL2012, V1996}  for the known results on 	weighted estimates for  the Bochner-Riesz means.

	\medskip
	\noindent{\bf Theorem B.} {\it
		Let $1 < p_0 < 2$, and define $ \bar{\delta}_n(p_0)$ by \eqref{BBLeq}. If $\delta> \bar{\delta}_n(p_0)$, then for every $p_0<p<2$  and for all weights $w\in A_{p/p_0}\cap   RH_{(2/p)'} $,
		$$
		\|S^{\delta}\|_{L^p(w)\to L^p(w)} \leq C\left( [w]_{A_{p/p_0}} [w]_{    RH_{(2/p)'}  } \right)^{\alpha}
		$$
		with
		$\alpha=\max\{ 1/(p-p_0),  1/(2-p)\}$ and $C=C(\delta, p, p_0, n)$ a constant. Similarly, 	
		if $2<p<p_0'$, then for all weights   $w\in A_{p/2}\cap    RH_{(p_0'/p)' }$,
		$$
		\|S^{\delta}\|_{L^p(w)\to L^p(w)} \leq C\left( [w]_{A_{p/2}} [w]_{    RH_{(p_0'/p)' }  }\right)^{\alpha}
		$$
		with
		$\alpha=\max\{ 1/(p-2),  (p_0'-1)/(p_0'-p)\}$. Moreover,
		for all $w$ such that $w^{2p_0/(2-p_0)} \in A_2$,  $S^{\delta}$ is bounded on $L^2(w)$.
		
	}

	\medskip
	
	Later on,
	Lacey, Mena and Reguera  \cite{LMR2019}  refined the approach in \cite{BBL2017} to extend
	a range of sparse bounds for all $0<\delta<{n-1\over 2}$, where the range of sparse bounds increases to the
	optimal range, as $\delta$ increases to the critical value, $\delta={n-1\over 2}$,
	even assuming only partial
	information on the Bochner-Riesz conjecture in dimensions $n\geq 3$. In dimension
	$n=2$,  they  proved a sharp range of sparse bounds.
	 In the plane 	$n=2$, Kesler and Lacey \cite{KL2018} obtained endpoint sparse bounds for Bochner-Riesz
	multipliers of order $\delta$. More recently, Beltran, Roos and Seeger \cite{BRS2025} obtained endpoint sparse
	bounds that are almost optimal in the plane, together with partial results in higher dimensions.	
	The topic has been quite active. We
	refer   to  \cite{BRS2024, BRS2025,  BBL2017,  BFP2016,  CCPO2017, CR2016, FN2019, KL2018,  L2017, LMR2019, L2013,  L2013JAM,  L2016,  LN2019} for more background  on sparse domination and  the quantification of the $L^p$-bounds for operators.

	\subsection{Bochner-Riesz means for elliptic operators.}
	Since the Bochner-Riesz means are radial Fourier multipliers, they can be defined in terms of the spectral resolution of
	the standard Laplace operator $-\Delta=-\sum_{i=1}^n \partial^2_{x_i}$. This point of view naturally allows
	us to extend the Bochner-Riesz means and the maximal Bochner-Riesz operator to
	an arbitrary positive self-adjoint operator. For this purpose assume  that  $(X, d, \mu)$ is a metric measure space  satisfying
	the doubling condition (see  \cite[Chapter 3]{CW}), that is,  there  is a constant $C>0$ such that
	\begin{align}\label{DP}
		\tag{D}
		\mu(B(x,2r))\leq C \mu(B(x, r)),\quad \forall\,r>0,\,x\in X.
	\end{align}
	If this is the case, there exist  $C, n$ such that for $\lambda\geq 1$ and $x\in X$
	\begin{align}\label{NNeq2.2}
	\mu(B(x, \lambda r))\leq C\lambda^n \mu(B(x,r)).
	\end{align}
	In the sequel we want to consider $n$ as small as possible. In general, one cannot take $n$ to be the infimum of the admissible exponents.
In the Euclidean space with Lebesgue measure, $n$ corresponds to the dimension of the space. Let
	  $L$ be a non-negative self-adjoint operator acting on the
	space $L^2(X)$, and let $dE_L(\lambda)$ be its spectral resolution. For any bounded Borel
	function $F \colon [0,\infty) \to \RR$, the spectral multiplier is defined by
	$$
	F(L)=\int_{0}^\infty F(\lambda) dE_L(\lambda).
	$$
	Let $\delta>0$. The Bochner-Riesz means associated with $L$ are defined by
	\begin{equation}\label{eq:operator-br}
		B^\delta_R(L):=\left(1-\frac{L}{R^2}\right)^\delta_+=\int_{0}^\infty \left(1-\frac{\lambda}{R^2}\right)^\delta_+ dE_L(\lambda).
	\end{equation}
	
	The development of a sparse theory for Bochner-Riesz means associated with the Laplace operator  motivates us to extend the corresponding bounds  and weighted estimates for Bochner-Riesz means associated with self-adjoint operators. For this purpose, we assume that the operator $L$ has the following finite speed propagation  property.
	To explain this property, given an operator $T$ and some $t>0$, let $\mathcal{D}_t=\{(x,y)\in X\times X:d(x,y)\le t\}$ and let $K_T$  denote the kernel of $T$. We write
	$\supp K_T\subseteq \mathcal{D}_t$
	if $K_T=0$ for $(x,y)\notin \mathcal{D}_t $.
	This  finite speed propagation  property  takes the form
	\begin{align}\label{FS}
		\tag{FS}
		\mathrm{supp}\ K_{\mathrm{cos}(t\sqrt{L})}\subseteq \mathcal{D}_t, \ \forall t>0.
	\end{align}
	We also assume  that the operator $L$ satisfies the Stein-Tomas restriction-type estimate for some $p\in [1,2)$, that is, for all $R>0$ and bounded Borel functions $F$ supported in $[0,R]$,
	\begin{align}\label{ST}
		\tag{$\mathrm{ST_{p,2}^2}$}
		\|F(\sqrt{L})\1_{B(x,r)}\|_{p\rightarrow 2}\leq C\mu(B(x,r))^{\frac{1}{2}-\frac{1}{p}}(Rr)^{n(\frac{1}{p}-\frac12)}\|F(R\cdot)\|_{2}
	\end{align}
	for all $x\in X$ and $r>R^{-1}$.
	Actually, many operators $L$ satisfy the property \eqref{ST}  for all $p\in [1,p_L]$, where $p_L\in[1,2)$ depends on the operator $L$.
	For the Laplace operator, one may take  $p_L=2(n+1)/(n+3)$. For the Schr\"odinger operators with nonnegative inverse-square potential, one may take $p_L=2n/(n+2)$, see \cite[p. 271]{COSY2016}.
	
	Restriction and Plancherel-type conditions are  basic ingredients in spectral multiplier theory. Duong, Ouhabaz and Sikora  \cite{DOS2002} use heat kernel estimates and Plancherel estimates to establish the spectral multiplier theorems. Chen, Ouhabaz, Sikora and Yan \cite{COSY2016} combined finite propagation with restriction-type estimates \eqref{ST} to obtain sharp multiplier theorems. Their results include uniform strong $(p,p)$ boundedness of $B_R^{\delta}(L)$ for $\delta>\delta_n(p)$,
	$$
	\sup_{R>0}\|B_R^{\delta}(L)\|_{p\to p}<\infty.
	$$
	The subsequent work of Chen, Lee, Sikora and Yan \cite{CLSY2020} studies maximal Bochner-Riesz means for elliptic-type operators under finite propagation and appropriate restriction estimates, with applications to several geometric and differential-operator settings. For more results concerning Bochner-Riesz means associated with elliptic-type operators, the reader is referred to \cite{CLSY2020,  COSY2016, CLY2023, CLWY2026,  DOS2002, DSY2011, GHS2013} and the references therein.

	It is of interest  to understand how the weighted operator norms of Bochner-Riesz means depend on the Muckenhoupt characteristic of $w$.
	Auscher and Martell \cite{AM2007} pioneered a general weighted theory based on off-diagonal estimates.
	Duong, Sikora and Yan \cite{DSY2011} obtained weighted H\"ormander-type multiplier results for non-negative self-adjoint operators on spaces of homogeneous type, assuming Gaussian heat kernel bounds and suitable Plancherel-type estimates, without requiring spatial regularity of the heat kernel. Their results yield weighted estimates for Bochner--Riesz means if $\delta>(n-1)/2$.

	 The purpose of this article is to establish  sparse bilinear forms   for the Bochner--Riesz means $B_R^\delta(L)$ below the critical index $0<\delta<(n-1)/2$   to derive  weighted   estimates from these bounds. Our main results are formulated in the following   Theorems~\ref{Thm11},
	 \ref{Pro5}  and \ref{Pro8}.
	
	
	\begin{theorem}\label{Thm11}
		Assume $(X, d, \mu)$ satisfies the doubling condition~\eqref{DP}.
		Assume that the operator $L$ satisfies the finite speed of propagation property \eqref{FS}  and there is a constant $p_L\in (1,2)$ such that the Stein-Tomas restriction-type condition \eqref{ST} holds for all $p\in [1,p_L]$. Let  $1\leq p_0\leq 2$,  $R>0$ and $\delta>\max\{\beta_n(p_0),0\}$.  For  all bounded compactly supported functions $f,g$, 
 there exists a sparse family $\mathcal{S}$ of dyadic cubes such that
		\begin{align}\label{importeq1}
			|\langle B_R^{\delta}(L)(f),g\rangle|\leq C\sum_{Q\in\mathcal{S}}\left(\fint_{6C_1Q}|f(x)|^{p_0}d\mu(x)\right)^{\frac1{p_0}}\left(\fint_{6C_1Q}|g(x)|^{2}d\mu(x)\right)^{\frac12}\mu(Q),
		\end{align}
		where the constant $C$ is independent of $R$,  $C_1\geq 1$ is a constant and
		\begin{align}\label{ceq}
			\beta_n(p_0):=
			\begin{cases}
				n\left(\frac{1}{p_0}-\frac{1}{2}\right)-\frac{1}{2}, & \text{\rm{if} }1 \leq p_0\leq p_L;\\
				\frac{\frac{1}{p_0}-\frac{1}{2}}{\frac{1}{p_L}-\frac{1}{2}}\left(n\left(\frac{1}{p_L}-\frac{1}{2}\right)-\frac12\right), & \text{\rm{if} } p_L\leq p_0\leq 2.
			\end{cases}
		\end{align}
	\end{theorem}
	The proof of Theorem~\ref{Thm11} will be given in Section \ref{sec:3}. It
	adapts the approach of  Benea-Bernicot-Luque \cite{BBL2017}, which uses the auxiliary maximal operator for Bochner-Riesz means to  construct sparse collections.
	However, we cannot directly apply their  technique to prove weak boundedness of the auxiliary maximal operator here.  This limitation arises because one cannot obtain sharp estimates for  multipliers mapping $L^1$ to $L^\infty$. Such estimates play an important role in the arguments of
	Benea-Bernicot-Luque and in the ``single scale" arguments of  Lacey-Mena-Reguera (see \cite[p. 122]{BBL2017} and \cite[Lemma~4.3]{LMR2019}).
	
	To overcome these obstacles,  we reduce the problem to proving the weak bound for a maximal  operator of  the  annular multipliers arising in the decomposition of Bochner-Riesz means. We then decompose the whole space $X$  via the finite speed of propagation property and obtain the $(p,2)$ restriction estimates of the annular multipliers to establish the weak bound of the auxiliary maximal operators.

	Combining the proof used to prove  Theorem~\ref{Thm11}  and some interpolation arguments, we obtain  $(p,q)$ sparse bilinear forms for the Bochner-Riesz means  $B_R^{\delta}(L)$. These bounds have applications to some $L^p(\ell^{q})$ estimates for Bochner-Riesz means.
	\begin{theorem}\label{Pro5}
		Assume $(X, d, \mu)$ satisfies
		the doubling condition~\eqref{DP}.
		Assume that the operator $L$ satisfies the finite speed of propagation property \eqref{FS} and
		the property  $(\textcolor{red}{\mathrm{ST}^2_{p_L,2}})
		$ for $p_L\in (1,2)$. Let $p,q\in [p_L,p_L']$ and $1\leq\ \frac1p+\frac1q\leq \frac{1}{p_L}+\frac12$.  For every $R>0$ and  all bounded compactly supported  functions $f,g$, 
 if $\delta>\delta_n(p_L)$, 		 there exists a sparse collection $\mathcal{S}$ such that
		\begin{align}
			\left|\left\langle B_R^\delta(L)(f),g\right\rangle\right|
			&\leq
			C\sum_{Q\in\mathcal{S}}\left(\fint_{6C_1Q}|f(x)|^{p}d\mu(x)\right)^{\frac1{p}}\left(\fint_{6C_1Q}|g(x)|^{q}d\mu(x)\right)^{\frac1q}\mu(Q).
		\end{align}
	\end{theorem}
	
	\begin{figure}[htbp]
		\centering
		\begingroup
		\pgfmathsetmacro{\regionA}{0.80}
		\pgfmathsetmacro{\regionB}{1-\regionA}
		\begin{tikzpicture}
			[  x=6.0cm, y=6.0cm,  font=\large,
			line cap=round, line join=round,  axis/.style={black,line width=0.7pt,->,>=stealth},
			guide/.style={gray!65,line width=0.4pt,dash pattern=on 0.35pt off 3.0pt},
			region edge/.style={black,line width=0.5pt},  vertex/.style={circle,fill=black,draw=black,inner sep=0.5pt},
			tick/.style={black,line width=0.5pt}]
			\coordinate (P4) at (\regionB,\regionA);  \coordinate (P3) at (0.5,\regionA);
			\coordinate (P2) at (\regionA,0.5);  \coordinate (P1) at (\regionA,\regionB);
			
			\draw[guide] (0,1) -- (1,1) -- (1,0);  \draw[guide] (0,\regionB) -- (P1);
			\draw[guide] (0,0.5) -- (P2);  \draw[guide] (0,\regionA) -- (P4);
			\draw[guide] (\regionB,0) -- (P4);  \draw[guide] (0.5,0) -- (P3);
			\draw[guide] (\regionA,0) -- (P1);  \draw[guide] (0,1) -- (1,0);
			
			\path[fill=white] (P4) -- (P3) -- (P2) -- (P1) -- cycle;
			\path[pattern=north west lines,pattern color=gray!28] (P4) -- (P3) -- (P2) -- (P1) -- cycle;
			
			\draw[region edge] (P4) -- (P1);  \draw[region edge] (P4) -- (P3) -- (P2) -- (P1);
			
			\draw[axis] (0,0) -- (1.115,0)    node[below=5pt] {$\frac{1}{p}$};
			\draw[axis] (0,0) -- (0,1.15)    node[left=5pt] {$\frac{1}{q}$};
			
			\foreach \x/\lab in {\regionB/{\frac{1}{p_L'}}, 0.5/{\frac{1}{2}},\regionA/{\frac{1}{p_L}},1/{1}}
			{\draw[tick] (\x,-0.012) -- (\x,0.012); \node[below=5pt] at (\x,0) {$\lab$};}
			\foreach \y/\lab in {\regionB/{\frac{1}{p_L'}},0.5/{\frac{1}{2}},\regionA/{\frac{1}{p_L}}, 1/{1}}
			{\draw[tick] (-0.012,\y) -- (0.012,\y);\node[left=6pt] at (0,\y) {$\lab$}; }
			\foreach \P in {P1,P2,P3,P4} {\node[vertex] at (\P) {};}
			\node[below right=3pt,font=\normalsize] at (P1) {$P_1$};
			\node[right=5pt,font=\normalsize]   at (P2) {$P_2$};
			\node[above=5pt,font=\normalsize]  at (P3) {$P_3$};
			\node[left=5pt,font=\normalsize]    at (P4) {$P_4$};
		\end{tikzpicture}
		\endgroup
		\caption{\strut The shaded trapezoid is the exponent region in Theorem \ref{Pro5} for some $1 < p_L < 2$. Its boundary is included.
			The sparse bounds for Bochner-Riesz means $B^\delta_R(L)$ hold for all $(\frac1p,\frac1q)$ in this trapezoid $P_1P_2P_3P_4$ if $\delta>\delta_n(p_L)$.}
		\label{fig:theorem-1-5-pq-region}
	\end{figure}
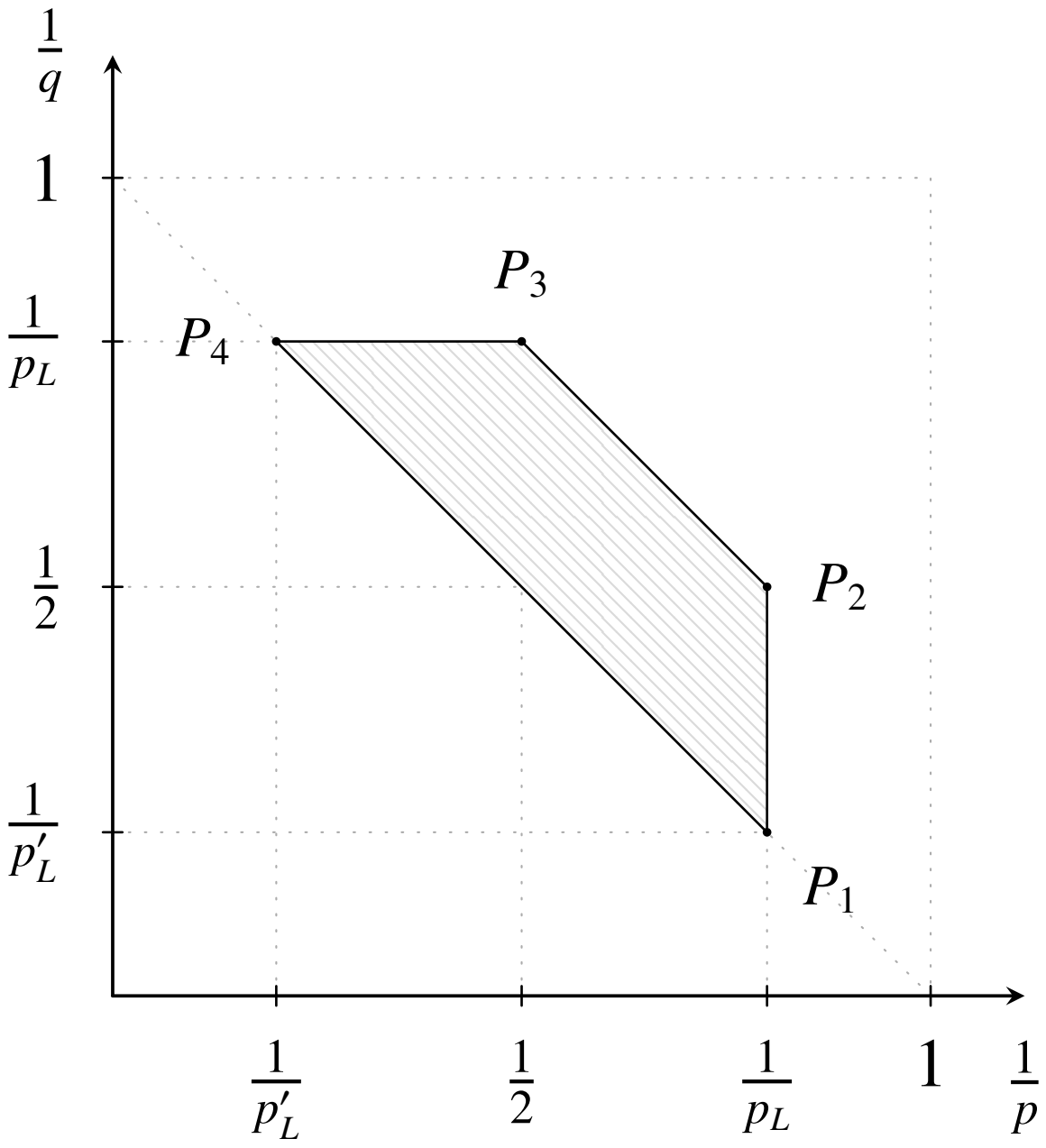


	By Theorem~\ref{Thm11}, we derive the subsequent weighted estimates for  Bochner-Riesz means:
	\begin{theorem}\label{Pro8}
		Assume $(X, d, \mu)$ satisfies the doubling condition~\eqref{DP}.
		Assume that the operator $L$ satisfies the finite speed of propagation property \eqref{FS}  and there is a constant $p_L\in (1,2)$ such that the property \eqref{ST} holds for all $p\in [1,p_L]$.
		Let $1 < p_0 < 2$  and $\delta > \max\{\beta_n(p_0),0\}$, where $\beta_n(p_0)$ is defined in \eqref{ceq}.
		If $p_0 < p < 2$, then
		\begin{align}\label{Pro8_1}
			\| B^\delta_R(L) \|_{L^p(w) \to L^p(w)} \leq C \big([w]_{A_{p/p_0}} [w]_{RH_{(2/p)'}}\big)^\alpha
		\end{align}
		is valid for every $w\in A_{p/p_0} \cap RH_{(2/p)'}$, with $\alpha = \max\{1/(p-p_0), 1/(2-p)\}$ and $C := C(n,\delta,p_0,p)$.
		On the other hand, if $2 < p < p_0'$, then
		\begin{align}\label{Pro8_2}
			\| B^\delta_R(L) \|_{L^p(w) \to L^p(w)} \leq C \big([w]_{A_{p/2}} [w]_{RH_{(p_0'/p)'}}\big)^\alpha
		\end{align}
	is valid for every $w\in A_{p/2} \cap RH_{(p_0'/p)'}$, with $\alpha = \max\{1/(p-2), (p_0'-1)/(p_0'-p)\}$.
		Additionally,
		\begin{align}\label{Pro8_3}
			B^\delta_R(L): L^2(w) \to L^2(w)
		\end{align}
		is valid for all $w$ such that $w^{2p_0/(2-p_0)} \in A_2$.
	\end{theorem}
	
	The paper is organized as follows. In Section \ref{sec:2}, we present a preliminary result and  establish two important propositions.
	Section \ref{sec:3} proves Theorem ~\ref{Thm11} using two propositions established in Section \ref{sec:2}. The proof adapts the sparse
	stopping-time argument of Bernicot-Frey-Petermichl \cite{BFP2016} and Benea-Bernicot-Luque \cite{BBL2017}, which uses maximal operators.
	In Section \ref{sec:4}  we  prove Theorem~\ref{Pro5} by combining  $(p,2)$ estimates for  the annular multipliers arising   in the decomposition of  Bochner-Riesz means and the interpolation arguments. In Section~\ref{sec:5}  we prove Theorem~\ref{Pro8} and give  applications and examples.

	\subsection{Notations}
	Unless otherwise stated,  $(X,d,\mu)$ denotes a metric measure space with Borel measure $\mu$ and  metric $d$.
	For $1\leq p\leq +\infty$, we write $L^p=L^p(X,d\mu)$ and denote the $L^p$ norm of $f$ by $\|f\|_p$. For $1\leq p,q\leq +\infty$, we denote  the operator norm of $T$ from $L^p$ to $L^q$ by $\|T\|_{p\to q}$.
	For $x\in X$ and $r>0$, let $B(x,r):=\{y\in X:\, d(x,y)<r\}$. We often write  $B$ if the centre $x$ and the radius $r$ are clear from the context.
	For $B=B(x,r)$ and $\lambda>0$,  $\lambda B$ denotes the $\lambda$-dilated ball
	which is the ball with the same centre as $B$ and radius $\lambda r$.
Given a compactly supported function $f$, we denote its support by $\supp f$. 	Given a measurable set $E$, we denote its characteristic function by $\1_E$.
	For any $f\in L^2(\RR)$,  $\hat{f}$ and $\check{f}$ denote the  Fourier transform and  inverse Fourier transform of $f$, respectively.
	\medskip

	\section{Preliminaries}\label{sec:2}
	\setcounter{equation}{0}

Let us recall some properties of   dyadic cube systems on  spaces of homogeneous type.
	\begin{lemma}\label{le2.1}
		Let $(X, d, \mu) $ be a space of homogeneous type.
		There exists a system of dyadic cubes $\{Q_\alpha^k\}_{k,\alpha}$ and constants $0<\rho<1$ and $\tau>0$ with the following properties.

		\begin{enumerate}
			\item[(i)]  For each $k\in\ZZ$, $X=\bigcup_{\alpha}Q_\alpha^k$ (disjoint union).
			
			\item[(ii)] If $k\geq \ell$, for any $\alpha,\beta$, either $Q_\alpha^k\subseteq Q_\beta^\ell$ or $Q_\alpha^k\cap Q_\beta^\ell=\varnothing$.
			
			\item[(iii)]  For each $Q_\alpha^\ell$ and $k\leq \ell$, there  exists a unique dyadic cube $Q_\beta^k$ so that $Q_\alpha^\ell\subseteq Q_\beta^k$.
			
			\item[(iv)] If $Q_{\alpha}^{k+1} \subset Q_{\beta}^{k}$,  for any $\alpha,\beta$, then  $\mu(Q_{\alpha}^{k+1}) \geq  \tau \mu(Q_{\beta}^{k})$.

\item[(v)] Let $n$ be the constant in \eqref{NNeq2.2}.   There  is a uniform integer $N$ so that for each $(k,\alpha)$,
		$$
		1\leq \#\left\{\beta:\    Q_\beta^{k+1}\subseteq Q_\alpha^k\right\}\leq N\ \  \mathrm{and}\ \
		Q_\alpha^k=\bigcup_{\beta:Q_\beta^{k+1}\subseteq Q_\alpha^k}Q_\beta^{k+1}.
		$$

\item[(vi)]  There is a constant $C_1\geq 1$  such that for  each $(k,\alpha)$ the following relation holds:
			$$
			B(x_{k,\alpha},\rho^k)\subseteq Q_\alpha^k\subseteq B(x_{k,\alpha},C_1\rho^k) \mathrm{\ \ for \ some \ } x_{k,\alpha}\in X.$$
		\end{enumerate}
	\end{lemma}
	\begin{proof}
		Properties~(i)-(vi) follow  from  \cite[Chapter~VI, Theorem~14]{C1990} or  \cite[Theorem~2.2]{HK2012}.
	\end{proof}

	In the following we assume that the operator $L$ satisfies the finite speed of propagation property \eqref{FS}  and there is a constant $p_L\in (1,2)$ such that the restriction  type condition \eqref{ST} holds for all $p\in [1,p_L]$.
	Let us first introduce  the Littlewood-Paley decomposition of the Bochner-Riesz multiplier and then define two associated maximal operators. Choose an even function  $\phi\in C_c^\infty(\RR)$  satisfying the following cutoff and partition-of-unity condition:  $\supp \phi\subseteq \{x:1/4\leq |x|\leq 3/4\}$, $\phi\equiv1$ on $\{3/8\leq |x|\leq 5/8\}$  and $\sum_{k\in \ZZ}\phi(2^{-k}x)=1$ for all $x>0$.
	Set $\phi_0(x)=\sum_{k\geq 0}\phi(2^{-k}x)$.  We  then  consider the following symbols.
	$$S^\delta_{0}(\lambda^2):=(1-\lambda^2)^{\delta}_+\phi_0(1-\lambda^2);\quad S^\delta_{k}(\lambda^2):=2^{-k\delta}(1-\lambda^2)^{\delta}_+\phi(2^{-k}(1-\lambda^2)),k<0.$$
	This yields the following decomposition:
	$$B^\delta_R(L)=\sum_{k\leq 0}2^{k\delta}S_k^\delta(\frac{L}{R^2}).$$
	We define two auxiliary  maximal operators associated with Bochner-Riesz means as follows.
	$$\mathcal{B}_{R}^{\delta,\ast}(f)(x)=\sup_{\substack{d(x,y)<C_1R^{-1}\epsilon,\\\epsilon>0}}\left(\fint_{ B(y,C_1R^{-1}\epsilon)}\Big|B_{R,\epsilon}^{\delta}(L)\left(\mathbf{1}_{B(x,3C_1R^{-1}\epsilon)^c}f\right)(z)\Big|^2d\mu(z)\right)^{\frac{1}{2}},$$
	and
	$$\mathcal{B}_{R}^{\delta,\ast\ast}(f)(x)=\sup_{\substack{d(x,y)<C_1R^{-1}\epsilon, \\\epsilon>0}}\left(\fint_{B(y,C_1R^{-1}\epsilon)}
	\Big|B_{R,\epsilon}^{\delta}(L)(f)(z)\Big|^2d\mu(z)\right)^{\frac{1}{2}},$$
	where
	$$B_{R,\epsilon}^{\delta}(L)f:=\sum_{2^k\epsilon\leq 1,\\ k\leq 0}2^{k\delta}S^\delta_{k}\left(\frac{L}{R^2}\right)f.$$

	We now state  two  propositions that will  be used in the proof of Theorem~\ref{Thm11}.
	Using the finite speed of propagation property and the Stein-Tomas restriction-type estimates, we derive the  off-diagonal estimates of annular multipliers and the  weak bound for the auxiliary maximal operators of Bochner-Riesz means.

	\begin{proposition}\label{Pro4}
		Assume that the operator $L$ satisfies the  property \eqref{FS} and  the  restriction-type condition~\eqref{ST} for all $p \in [1,p_L]$.
		Let $p_0\in[1,2]$, and let $\beta_n(p_0)$ be defined by \eqref{ceq}.
		For every $x_0\in X$, and $k \leq 0$ with $2^k \epsilon \geq 1$, we have for any arbitrarily large exponent $N$
		\begin{align*}
			&\left(\fint_{B(x_0,C_1R^{-1}\epsilon)}\Big|S^\delta_{k}\left(\frac{L}{R^2}\right)(\mathbf{1}_{B(x_0,2C_1R^{-1}\epsilon)^c}f )(y)\Big|^2 d\mu(y)\right)^{\frac12}\\
&\leq C_N2^{-k\beta_n(p_0)}\sum_{j\geq -k, 2^{j+2}\geq 2C_1\epsilon}  2^{-(j+k)N} \left( \fint_{B(x_0,2^{j+2}R^{-1})}|f|^{p_0}d\mu \right)^{\frac{1}{p_0}}.
		\end{align*}		
	\end{proposition}
	
\smallskip

	\begin{proposition}\label{Pro3}
		Assume that the operator $L$ satisfies the finite speed of propagation property \eqref{FS} and  the Stein-Tomas restriction-type condition \eqref{ST} for all  $p \in [1,p_L]$. Let $p_0\in[1,2]$.  Then for every $\delta > \beta_n(p_0)$,  the maximal operators $\mathcal{B}_R^{\delta,*}$ and $\mathcal{B}_R^{\delta,**}$ are of weak type $(p_0,p_0)$.
	\end{proposition}

	It should be noticed that if  $\mathcal{B}_R^{\delta,**}$ is of weak type $(p,p)$ for some $p$, then by the Lebesgue differentiation theorem, we have
	\begin{align*}
		|B^{\delta}_R(L)(f)(x)| & \leq \mathcal{B}^{\delta,**}_R(f)(x)\quad   \mathrm{for }  \ \  \mathrm{a.e. } \  x\in X.
	\end{align*}

	\subsection{Proof of Proposition~\ref{Pro4} }\label{sec2.1}
	
	We start by recalling some properties of the finite speed of propagation property~\eqref{FS}.
	See, for example \cite[Theorem 2]{S2004}. By Fourier inversion,  every  even function  $F$ with  $\widehat{F}\in L^1(\RR)$ satisfies
	$$F(\sqrt{L})=\frac{1}{2\pi}\int_{-\infty}^{+\infty}\widehat{F}(t)\cos(t\sqrt{L})\mathrm{d}t.$$
	By \cite[Lemma I.1]{COSY2016},   if  supp\,$\widehat{F}\subseteq [-t,t]$, then
	\begin{align}\label{FS2}
		{\rm supp\  }K_{F(\sqrt{L})}\subseteq  \{(x,y)\in X\times X:d(x,y)\leq t\}:=\mathcal{D}_t,
	\end{align}
	which will be  used   in the sequel.
	\begin{proof}[Proof of Proposition~\ref{Pro4}]
		Fix an even function $\eta\in C_c^\infty(\RR)$  supported in $\{t: |t|\leq 2\}$ and  equal to $1$ on $\{t: |t|\leq 1\}$.
		Fix $k\leq 0$. Set
		$$\zeta_{-k}(t)=\eta(2^{k}t);\quad\quad \zeta_j(t)=\eta(2^{-j}t)-\eta(2^{-j+1}t),\ \ j>-k,$$
		such that
		$$\sum_{j\geq -k}\zeta_j(t)\equiv 1 ,\quad \forall t>0.$$
		For $j\geq -k$, let $\widetilde{S}^\delta_{k}(\lambda):=S^\delta_{k}(\lambda^2)$. Set
		$$\phi_{k,j}(t):=\frac{1}{2\pi}\int_{\RR}\zeta_j(\lambda) \widehat{\widetilde{S}^\delta_{k}}(\lambda)e^{it\lambda}d\lambda.$$
		Since supp\,$\widehat{\phi_{k,j}}\subseteq [-2^{j+1},2^{j+1}]$,   \eqref{FS2} gives that
		$$\mathrm{supp} K_{\phi_{k,j}(R^{-1}\sqrt{L})}\subseteq \{(x,y)\in X\times X: d(x,y)\leq 2^{j+1} R^{-1}\}.$$
		Choose an even function $\psi$ such that  $\supp \psi\subseteq \{t:|t|\leq 4\}$ and $\psi\equiv 1$ on $\{t:|t|\leq 2\} $. Define

		$$\psi_{k,0}(t):=\psi(2^{-k}(1-t));\quad  \psi_{k,\ell}(t):=\psi(2^{-k-\ell}(1-t))-\psi(2^{-k-\ell+1}(1-t)),\ell \geq 1.$$
The functions $\{\psi_{k,\ell}(t)\}_{\ell}$ satisfy $\sum_{\ell\geq 0} \psi_{k,\ell}(t)=1$. 		This yields the following decomposition,
		$$\phi_{k,j}\left(\frac{\sqrt{L}}{R}\right)=\sum_{\ell\geq 0}   \left(\phi_{k,j}\psi_{k,\ell}\right)\left(\frac{\sqrt{L}}{R}\right).$$
		Note that for all $\ell\geq 0$, supp$(\phi_{k,j}\psi_{k,\ell})\subseteq [1-2^{k+\ell+2},1+2^{k+\ell+2}]$. Moreover, if $\ell\geq1$, then $\phi_{k,j}\psi_{k,\ell}(s)=0$ for $s\in(1-2^{\ell+k},1+2^{\ell+k})$. Let $a_p=\frac{1}{p}-\frac12$ and $W_j=B(x_0,2^{j+2}R^{-1})$.
		By the Stein-Tomas restriction-type condition~\eqref{ST}, we obtain the following estimate for  $p\in [1,p_L]$.
		
		\begin{align*}
			&   \left\| \Big(\phi_{k,j}\psi_{k,\ell}\Big)\left(\frac{\sqrt{L}}{R}\right)\1_{W_j}f\right\|_{2}
			\leq  C\mu(W_j)^{-a_p}  \left\|\1_{W_j}f\right\|_{p}C(k,j,\ell),
		\end{align*}
		where
		$$C(k,j,\ell):=\left(2^{j+2}\Big(1+2^{\ell+k+2}\Big)\right)^{na_p} \Big\|\Big(\phi_{k,j}\psi_{k,\ell}\Big)((1+2^{\ell+k+2})\cdot)\Big\|_{L^2(\RR^+)}.$$
		By calculation (or see \cite[p. 18]{Ch1985}, \cite[p. 3809]{CLSY2020}), we have, for any large $N>0$,
		\begin{align}\label{pro43}
			| \phi_{k,j}(s)|\leq
			\begin{cases}
				C2^{-(j+k)N}, & \mbox{if } |s|\in [1-2^k,1+2^k]; \\
				C2^{j+k}(1+2^j|\ |s|-1|)^{-N}, & \mathrm{otherwise}.
			\end{cases}
		\end{align}
		For every $\ell\geq0$,   $\psi_{k,\ell}$ is supported in $[1-2^{\ell+k+2},1+2^{\ell+k+2}]$. Moreover,  $\psi_{k,\ell}=0$ in
		$[1-2^{\ell+k},1+2^{\ell+k}]$ for  $\ell\geq 1$. From estimate~\eqref{pro43}, we have
		\begin{align}\label{pro44}
			& \left\| (\phi_{k,j}\psi_{k,\ell})((1+2^{\ell+k+2})\cdot)\right\|_{L^2(\RR^+)}
			\leq \begin{cases}
				C2^{\frac{k}2}2^{-(k+j)N}2^{-\ell N}, & \mbox{if } 2^{\ell+k}\leq 1 ;\\
				C2^{-(k+j)N}2^{-\ell N}, & \mbox{if } 2^{\ell+k}>1.
			\end{cases}
		\end{align}
		\begin{align}\label{pro45}
			\left\| (\phi_{k,j}\psi_{k,\ell})((1+2^{\ell+k+2})\cdot)\right\|_{L^\infty(\RR^+)}\leq  C2^{-(k+j)N}2^{-\ell N},\quad \forall\ell \geq 0,\ j\geq -k.
		\end{align}
		Given $p_0\in[1,2]$, we  divide the discussion of $\left\| \phi_{k,j}\left(\frac{\sqrt{L}}{R}\right)\1_{W_j}\right\|_{p_0\rightarrow 2}$ into two cases as follows.
		
		{\it{Case~1.} }  $1\leq p_0\leq p_L$.

		$$\sum_{\ell\geq 0}C(k,j,\ell)=\sum_{0\leq \ell\leq -k}C(k,j,\ell)+\sum_{\ell> -k}C(k,j,\ell).$$
		Note that $\beta_n(p_0)=na_{p_0}-\frac12$ when $1\leq p_0\leq p_L$. From \eqref{pro44}, we have
		\begin{align*}
			\sum_{0\leq \ell\leq -k}C(k,j,\ell)& \leq C\sum_{0\leq \ell\leq -k}
			2^{\frac{k}{2}}  \left(2^{j+2}\Big(1+2^{\ell+k+2}\Big)\right)^{na_{p_0}}
			2^{-(k+j)N}2^{-\ell N}\\
			&\leq    C2^{-k(na_{p_0}-\frac{1}{2})} \sum_{0\leq \ell\leq -k} 2^{-\ell N}2^{-(j+k)(N-na_{p_0})}\\
			&\leq  C 2^{-k(na_{p_0}-\frac{1}{2})}2^{-(j+k)(N-na_{p_0})} ,
		\end{align*}
		and
		\begin{align*}
			\sum_{ \ell> -k}C(k,j,\ell)& \leq C\sum_{\ell> -k}
			\left(2^{j+2}\Big(1+2^{\ell+k+2}\Big)\right)^{na_{p_0}}
			2^{-(k+j)N}2^{-\ell N}\\
			&\leq    C\sum_{\ell >-k} 2^{-j (N-na_{p_0})}2^{-(\ell+k)(N-na_{p_0})}\\
			&\leq  C 2^{-j(N-na_{p_0})} .
		\end{align*}
		Therefore, for any $M>0$
		\begin{align}\label{neweq1}
			&   \left\| \phi_{k,j}\left(\frac{\sqrt{L}}{R}\right)\1_{W_j}f\right\|_{2}\leq C2^{-k(na_{p_0}-\frac12)}2^{-(j+k)M}\mu(W_j)^{-a_{p_0}}  \left\|\1_{W_j}f\right\|_{p_0}.
		\end{align}

		{\it{  Case~2.} }  $p_L\leq p_0\leq 2$. 		
		\noindent By the spectral theorem and \eqref{pro45}, we obtain
		\begin{align*}
			\left\| \Big(\phi_{k,j}\psi_{k,\ell}\Big)\left(\frac{\sqrt{L}}{R}\right)\1_{W_j}f\right\|_{ 2}
			\leq C    \|\phi_{k,j}\psi_{k,\ell}\|_{L^\infty(\RR^+)} \|\1_{W_j}f\|_2\leq C 2^{-(k+j)N}2^{-\ell N}\|\1_{W_j}f\|_2,
		\end{align*}
		which,  combined with \eqref{pro45}, implies that
		\begin{align}\label{pro42}
			\left\| \phi_{k,j}\left(\frac{\sqrt{L}}{R}\right)\1_{W_j}f\right\|_{ 2}
			\leq C 2^{-(k+j)N}\|\1_{W_j}f\|_2.
		\end{align}
		Next, we interpolate the  estimate~\eqref{neweq1} with estimate~\eqref{pro42} for $p_0\in [p_L,2]$.  Let
		$\frac{1}{p_0}=\frac{\theta}{p_L}+\frac{1-\theta}{2},$ i.e.
		$\theta=(\frac{1}{p_0}-\frac12)/(\frac{1}{p_L}-\frac12).$ Note that $\theta[n(\frac{1}{p_L}-\frac12)-\frac12]=\beta_n(p_0)$. Then
		\begin{align}\label{neweq2}
			 \left\| \phi_{k,j}\left(\frac{\sqrt{L}}{R}\right)\1_{W_j}f\right\|_{2}
			&\leq C2^{-k\beta_n(p_0)}2^{-(j+k)N}\mu(W_j)^{\frac12-\frac{1}{p_0}}  \left\|\1_{W_j}f\right\|_{p_0} .
		\end{align}
		Combining Case~1 and Case~2, we have, for $1\leq p_0\leq 2$,
		\begin{align}\label{neweq25}
			\left\| \phi_{k,j}\left(\frac{\sqrt{L}}{R}\right)\1_{W_j}f\right\|_{2}
			&\leq C2^{-k\beta_n(p_0)}2^{-(j+k)N}\mu(W_j)^{\frac12-\frac{1}{p_0}}  \left\|\1_{W_j}f\right\|_{p_0} .
		\end{align}
		From the finite speed propagation property, we have
		\begin{align}\label{pro400}
			\nonumber&\left(\fint_{B(x_0,C_1R^{-1}\epsilon)}\Big|S^\delta_{k}\left(\frac{L}{R^2}\right)\Big(\mathbf{1}_{B(x_0,2C_1R^{-1}\epsilon)^c}f \Big)(y)\Big|^2 d\mu(y)\right)^{\frac12}\\
			\nonumber &\leq \sum_{j\geq -k}
			\left(\fint_{B(x_0,C_1R^{-1}\epsilon)}\left| \phi_{k,j}\left(\frac{\sqrt{L}}{R}\right)
			\left(\mathbf{1}_{ B(x_0,2C_1R^{-1}\epsilon)^c}f \right)(y)\right|^2 d\mu(y)\right)^{\frac12}\\
			&\leq \sum_{\substack{j\geq -k,\\2^{j+2}\geq 2C_1\epsilon}}
			\left(\fint_{B(x_0,C_1R^{-1}\epsilon)}\left| \phi_{k,j}\left(\frac{\sqrt{L}}{R}\right)
			\left(\mathbf{1}_{B(x_0,2^{j+2}R^{-1})\bigcap B(x_0,2C_1R^{-1}\epsilon)^c}f \right)(y)\right|^2 d\mu(y)\right)^{\frac12},
		\end{align}
		where, in the last inequality, we use the   fact that, if $y\in B(x_0,C_1R^{-1}\epsilon)$, $z\in B(x_0,2C_1R^{-1}\epsilon)^c$ and $2^{j+2}<2C_1\epsilon$, then $ (y,z)\notin \mathcal{D}_{2^{j+1}R^{-1}}.$
		
		\noindent	Fix $N>n/2$. By \eqref{neweq25} and the doubling condition~\eqref{DP},  we have, for any $1\leq p_0\leq 2$,
		\begin{align}\label{pro401}
			\nonumber & \left(\fint_{B(x_0,C_1R^{-1}\epsilon)}\left| \phi_{k,j}\left(\frac{\sqrt{L}}{R}\right)
			\left(\mathbf{1}_{B(x_0,2^{j+2}R^{-1})\bigcap B(x_0,2C_1R^{-1}\epsilon)^c}f \right)\right|^2 d\mu\right)^{\frac12}\\
			\nonumber &\leq  C 2^{-k\beta_n(p_0)}2^{-(j+k)N}\left(\frac{\mu(B(x_0,2^{j+2}R^{-1}))}{\mu(B(x_0,C_1R^{-1}\epsilon))}\right)^{\frac12}
			\left( \fint_{B(x_0,2^{j+2}R^{-1})}|f|^{p_0}d\mu \right)^{\frac{1}{p_0}}\\
			\nonumber&\leq C(2^{j}\epsilon^{-1})^{\frac{n}{2}}  2^{-k\beta_n(p_0)}2^{-(j+k)N} \left( \fint_{B(x_0,2^{j+2}R^{-1})}|f|^{p_0}d\mu \right)^{\frac{1}{p_0}} \\
			& \leq C2^{-k\beta_n(p_0)}2^{-(j+k)(N-\frac{n}2)}\left( \fint_{B(x_0,2^{j+2}R^{-1})}|f|^{p_0}d\mu \right)^{\frac{1}{p_0}},
		\end{align}
		where, in the last inequality, we use $2^{k}\epsilon\geq1$.
		
		\noindent By \eqref{pro400} and \eqref{pro401}, 
 we obtain that there is a constant $C$  which is independent of $R,\epsilon$ such that
		\begin{align*}
			&\left(\fint_{B(x_0,C_1R^{-1}\epsilon)}\Big|S^\delta_{k}\Big(\frac{L}{R^2}\Big)\Big(\mathbf{1}_{B(x_0,2C_1R^{-1}\epsilon)^c}f \Big)(y)\Big|^2 d\mu(y)\right)^{\frac12}\\
&\leq C 2^{-k\beta_n(p_0)} \sum_{j\geq -k, 2^{j+2}\geq 2C_1\epsilon}  2^{-(j+k)(N-\frac{n}2)} \left( \fint_{B(x_0,2^{j+2}R^{-1})}|f|^{p_0}d\mu \right)^{\frac{1}{p_0}}.
		\end{align*}
		
		This finishes the proof of Proposition~\ref{Pro4}.
	\end{proof}

	\subsection{Proof of Proposition~\ref{Pro3}}
	To prove Proposition~\ref{Pro3}, we require the following Lemmas~\ref{Pro2}-\ref{Lemma6}.
	Recall that  $C_1$ is the constant in Lemma~\ref{le2.1}.
	
	\begin{lemma}\label{Pro2}
		Assume that the operator $L$ satisfies the finite speed of propagation property \eqref{FS} and  the property \eqref{ST} for all  $p \in [1,p_L]$. Let $p_0 \in [1,2]$. Then, for any  $\epsilon\geq 1$ with $2^k \epsilon \leq 1$, $k \leq 0$  and for any $\alpha> \beta_n(p_0)$, we have
		$$
		\left(\fint_{B(x_0,2C_1R^{-1}\epsilon)}\left|S^\delta_{k}\left(\frac{L}{R^2}\right)\Big( \mathbf{1}_{B(x_0,3C_1R^{-1}\epsilon)}f\Big)\right|^2 d\mu(z)\right)^{\frac12}
		\leq C2^{-k\alpha}\left(\fint_{B(x_0,3C_1R^{-1}\epsilon)}|f(z)|^{p_0} d\mu(z)\right)^{\frac1{p_0}}.
		$$
	\end{lemma}
\smallskip

\begin{lemma}\label{Pro10}
Let $0<\epsilon<1$ and $1\le p_0\le 2$. Then $B_{R,\epsilon}^\delta(L)=B_R^\delta(L)$, and for any $x_0\in X$,
$$
\bigg(\fint_{B(x_0,2C_1R^{-1}\epsilon)} \big|B_R^\delta(L)\big(\mathbf 1_{B(x_0,3C_1R^{-1}\epsilon)} f\big)\big|^2\,d\mu\bigg)^{\frac12}
\leq C\left(\fint_{B(x_0,3C_1R^{-1}\epsilon)}|f|^{p_0} d\mu\right)^{\frac1{p_0}}.
$$
\end{lemma}

Define
	\begin{align*}
		\mathcal{A}_{k,R}(f)(x)
		&=\sup_{0<r\leq \frac{2C_1}{2^kR}}
		\left(
		\fint_{B(x,r)}
		\left|S_k^\delta\left(\frac{L}{R^2}\right)(f)(z)\right|^2
		\,d\mu(z)
		\right)^{\frac12}.
	\end{align*}
	\begin{lemma}\label{Lemma6}
		Assume that the operator $L$ satisfies the property \eqref{FS} and  the property \eqref{ST} for any  $p \in [1,p_L]$.
		For $1\leq p_0\leq 2$, if $\delta>\beta_n(p_0)$, $\mathcal{A}_{k,R}$ is of weak type $(p_0,p_0)$, i.e.,
		\begin{align*}
			\mu\{x\in X:\mathcal{A}_{k,R}f(x)>\lambda\}
			&\le C_{p_0,\delta}\lambda^{-p_0}2^{-k\beta_n(p_0)p_0}\|f\|_{p_0}^{p_0},\  \forall \lambda>0.
		\end{align*}
	\end{lemma}

	\bigskip

	\begin{proof}[Proof of Proposition~\ref{Pro3}]
		First, we apply Lemmas~\ref{Pro2}-\ref{Lemma6} to prove Proposition~\ref{Pro3}.
		Fix $x$. Set $r:=C_1R^{-1}\epsilon$.  If $d(x,y)<r$, then
		$$
		B(y,r)\subset B(x,2r)\subset B(y,3r),
		\
		\mu(B(x,2r))\leq   C\mu(B(y,r)).
		$$
		Assume  $p_0\in[1,2]$. Using Lemma~\ref{Pro2} and the doubling condition~\eqref{DP}, we  obtain, for $\epsilon\geq 1$,
		\begin{align}\label{prop3eq0}
			\nonumber &\left(\fint_{B(y,r)}\Big|B^\delta_{R,\epsilon}(L)\Big(f \mathbf{1}_{B(x,3r)} \Big)(z)  \Big|^2 d\mu(z)  \right)^{\frac12} \\
			\nonumber   &\leq C\left(\fint_{B(x,2r)}\Big|B^\delta_{R,\epsilon}(L)\Big(f \mathbf{1}_{B(x,3r)} \Big)(z)  \Big|^2 d\mu(z)  \right)^{\frac12} \\
			\nonumber   &\leq C\sum_{k:k\leq 0, 2^k\epsilon\leq 1}2^{k\delta} \left(\fint_{B(x,2r)}\Big|S^\delta_{k}\Big(\frac{L}{R^2}\Big)\Big(f \mathbf{1}_{B(x,3r)} \Big)(z)\Big|^2d\mu(z)\right)^{\frac12}\\
			\nonumber  &\leq C\sum_{k:k\leq 0,2^k\epsilon\leq 1}2^{k(\delta-\alpha)}\left(\fint_{B(x,3r)}|f(z)|^{p_0}d\mu(z)\right)^{\frac{1}{p_0}}\\
			&\leq C_{\delta}M_{p_0}(f)(x),
		\end{align}
		where we select $\delta>\alpha>\beta_n(p_0)$.		
		If $0<\epsilon<1$, $B^\delta_{R,\epsilon}(L)=B^\delta_{R}(L)$. From the above inequality and  Lemma~\ref{Pro10}, we have
		$$\mathcal{B}_R^{\delta,*}(f)(x)\leq C_{\delta}M_{p_0}(f)(x)+\mathcal{B}_R^{\delta,**}(f)(x).$$
		Since the Hardy-Littlewood maximal function $M_{p_0}$ is of weak type  $(p_0,p_0)$, it  remains to establish the weak-type $(p_0,p_0)$ bound for  $\mathcal{B}_R^{\delta,**}$.

		
		We  apply Minkowski's inequality on a fixed averaging ball to obtain
		\begin{equation}
			\begin{aligned}
				&\left(
				\fint_{B(y,r)}\Big|B_{R,\epsilon}^{\delta}(L)f\Big|^2\,d\mu	\right)^{\frac12}
				\leq C
				\sum_{\substack{k\le0,\\2^k\epsilon\le1}}2^{k\delta}
				\left(			\fint_{B(x,2r)}\Big|S^\delta_{k}\left(\frac{L}{R^2}\right)f\Big|^2\,d\mu
				\right)^{\frac12}.
			\end{aligned}
		\end{equation}
		Since $2^k\epsilon\leq  1$ and $r=C_1R^{-1}\epsilon$, we have $2r\leq  2C_1/(2^kR)$. Hence
		\begin{align}
			\nonumber&\sum_{\substack{k\leq0,\\2^k\epsilon\le1}}2^{k\delta}
			\left(\fint_{B(x,2r)}\Big|S^\delta_{k}\left(\frac{L}{R^2}\right)f\Big|^2\,d\mu
			\right)^{\frac12}\\
			&\leq \sum_{\substack{k\leq0,\\2^k\epsilon\le1}}
			2^{k\delta}\mathcal{A}_{k,R}f(x)
			\le\sum_{k\le0}2^{k\delta}\mathcal{A}_{k,R}f(x),
		\end{align}
		which gives
		\begin{equation}\label{neweq36}
			\mathcal{B}_R^{\delta,**}f(x)
			\le C\sum_{k\le0}2^{k\delta}\mathcal{A}_{k,R}f(x).
		\end{equation}

		Let $s=\delta-\beta_n(p_0)>0$ and choose $w_k=(1-2^{-s/2})2^{ks/2}, k\le0.$
		The geometric series gives $w_k>0$ and $\sum_{k\le0}w_k=1$. 
		By Lemma~\ref{Lemma6},
		$$
		\mu\{x\in X:2^{k\delta}\mathcal{A}_{k,R}f(x)>t\}\le C_{p_0}t^{-p_0}2^{ksp_0}\|f\|_{p_0}^{p_0},
		\qquad t>0.
		$$
		If all the inequalities $2^{k\delta}\mathcal{A}_{k,R}f(x)\le\lambda w_k$ hold, then $\sum_{k\leq0} 2^{k\delta}\mathcal{A}_{k,R}f(x)\le\lambda$. Therefore,
		$$
		\Bigg\{x\in X:\sum_{k\le0}2^{k\delta}\mathcal{A}_{k,R}f(x)>\lambda\Bigg\}
		\subset\bigcup_{k\le0}\Bigg\{x\in X:2^{k\delta}\mathcal{A}_{k,R}f(x)>\lambda w_k\Bigg\}.
		$$
		Consequently,
		\begin{align*}
			\mu\Bigg\{x\in X:\sum_{k\le0}2^{k\delta}\mathcal{A}_{k,R}f(x)>\lambda\Bigg\}
			&\le C_{p_0}\lambda^{-p_0}\|f\|_{p_0}^{p_0}
			\sum_{k\le0}2^{ksp_0}w_k^{-{p_0}}
			\\
			&=C_{p_0}\lambda^{-p_0}\|f\|_{p_0}^{p_0}
			(1-2^{-s/2})^{-p_0}\sum_{k\le0}2^{ksp_0/2}
			\\
			&=\frac{C_{p_0}(1-2^{-s/2})^{-p_0}}{1-2^{-sp_0/2}}
			\lambda^{-p_0}\|f\|_{p_0}^{p_0}.
		\end{align*}
		Combining this with \eqref{neweq36}, we obtain that if $\delta>\beta_n(p_0)$,
		\begin{equation*}
			\mu\{x\in X:\mathcal{B}_R^{\delta,**}f(x)>\lambda\}
			\le C_{p_0,\delta}\lambda^{-p_0}\|f\|_{p_0}^{p_0}.
		\end{equation*}
		Therefore, $\mathcal{B}_R^{\delta,**}$ is of weak type  $(p_0,p_0)$, and so is $\mathcal{B}_R^{\delta,*}$.
		In the sequel, to finish the proof of Proposition~\ref{Pro3}, it suffices to prove Lemmas~\ref{Pro2}-\ref{Lemma6}.
		
	\end{proof}

	\begin{proof}[Proof of Lemma~\ref{Pro2}]
		Set $r:=C_1R^{-1}\epsilon$.
		Let $\tilde{f}=\mathbf{1}_{B(x_0,3r)}f$. For $p_0\in [1,p_L]$, by condition~\eqref{ST}, we have
		\begin{align}\label{neweq51}
			&\left(\int_{B(x_0,2r)}\Big|S^\delta_{k}\left(\frac{L}{R^2}\right)(\tilde{f} )(z)\Big|^2 d\mu(z)\right)^{\frac12}
			\leq C\mu(B(x_0,r))^{\frac12-\frac1{p_0}}\epsilon^{n(\frac{1}{p_0}-\frac12)}\|\widetilde{S}^\delta_{k}\|_{L^2(\RR^+)}||\tilde{f}\|_{p_0}.
		\end{align}
		If $k=0$, $ \|\widetilde{S}^\delta_{k}\|_{L^2(\RR^+)}\leq C$. If $k<0$,
		\begin{align}\label{neweq52}
			\left \|\widetilde{S}^\delta_{k}\right\|_{L^2(\RR^+)}=   \left(\int_0^{\infty}   \Big|2^{-k\delta}(1-\lambda^2)_+^\delta \phi(2^{-k}(1-|\lambda|^2))  \Big|^2 d\lambda   \right)^{\frac12}\leq C2^{\frac{k}2}.
		\end{align}
		Hence, we have
		\begin{align*}
			\left(\fint_{B(x_0,2r)}\Big|S^\delta_{k}(\frac{L}{R^2})(\tilde{f})(x)\Big|^2d\mu(x)\right)^{\frac12} & \leq C2^{\frac{k}2}\epsilon^{n(\frac1{p_0}-\frac12)}
			\left(\fint_{B(x_0,3r)}|\tilde{f}(x)|^{p_0}d\mu(x)\right)^{\frac1{p_0}}\\
			&\leq C2^{-k[n(\frac{1}{p_0}-\frac12)-\frac12]}
			\left(\fint_{B(x_0,3r)}|\tilde{f}(x)|^{p_0}d\mu(x)\right)^{\frac1{p_0}},
		\end{align*}
		where, in the last inequality, we use $2^k\epsilon \leq 1$.
		
		Interpolating the preceding estimate with  the trivial $L^2$-bound of $S^\delta_{k}(L/R^2)$,  we obtain that for $p_L\leq p_0\leq 2$,
		\begin{align*}
			\left(\fint_{B(x_0,2r)}\Big|S^\delta_{k}(\frac{L}{R^2})(\tilde{f})(x)\Big|^2d\mu(x)\right)^{\frac12} & \leq C2^{-k\theta\big[n(\frac{1}{p_L}-\frac12)-\frac12\big]}
			\left(\fint_{B(x_0,3r)}|\tilde{f}(x)|^{p_0}d\mu(x)\right)^{\frac{1}{p_0}}\\
			&\leq C2^{-k\beta_n(p_0)}
			\left(\fint_{B(x_0,3r)}|\tilde{f}(x)|^{p_0}d\mu(x)\right)^{\frac{1}{p_0}},
		\end{align*}
		where $\theta =( \frac{1}{p_0}-\frac{1}{2})/(\frac{1}{p_L}-\frac{1}{2})$.

		\noindent Therefore, when $\alpha>\beta_n(p_0)$, there exists a constant $C$ which is independent of $R,\epsilon$ such that
		$$
		\left(\fint_{B(x_0,2C_1R^{-1}\epsilon)}\left|S^\delta_{k}\left(\frac{L}{R^2}\right)\Big( \mathbf{1}_{B(x_0,3C_1R^{-1}\epsilon)}f\Big)\right|^2 d\mu(z)\right)^{\frac12}
		\leq C2^{-k\alpha}\left(\fint_{B(x_0,3C_1R^{-1}\epsilon)}|f(z)|^{p_0} d\mu(z)\right)^{\frac1{p_0}}.
		$$

		This finishes the proof of Lemma~\ref{Pro2}.
		
	\end{proof}

\begin{proof}[Proof of Lemma~\ref{Pro10}]
  Set $r = C_1 R^{-1}\epsilon$ and $s=C_1R^{-1}$. Then $B(x_0,r)\subseteq B(x_0,s)$, since $0<\epsilon<1$.
 If $1\le p_0 \le p_L$, by the Stein-Tomas restriction-type condition~\eqref{ST}, we have
\begin{align}\label{eq10_1}
\bigg(\int_{B(x_0,2r)} \big|B_R^\delta(L)\big(\mathbf 1_{B(x_0,3r)} f\big)\big|^2\,d\mu\bigg)^{\frac12}
&\le C\mu(B(x_0,3s))^{-(\frac1{p_0}-\frac12)}
\Big(\int_{B(x_0,3r)} |f|^{p_0}\,d\mu\Big)^{\frac1{p_0}}.
\end{align}
 If $p_L\le p_0 \le 2$, by the spectral theorem, we have
\begin{align}\label{eq10_2}
\bigg(\int_{B(x_0,2r)} \big|B_R^\delta(L)\big(\mathbf 1_{B(x_0,3r)} f\big)\big|^2\,d\mu\bigg)^{\frac12}
\leq C\Big(\int_{B(x_0,3r)} |f|^2\,d\mu\Big)^{\frac12}.
\end{align}
Interpolation with \eqref{eq10_1} and \eqref{eq10_2} yields, if $1\le p_0\le 2$,
\begin{align}\label{eq10_3}
\Big(\int_{B(x_0,2r)} \big|B_R^\delta(L)\big(\mathbf 1_{B(x_0,3r)} f\big)\big|^{2}\,d\mu\Big)^{\frac1{2}}
\leq C\mu(B(x_0,3s))^{-(\frac1{p_0}-\frac12)}\Big(\int_{B(x_0,3r)} |f|^{p_0}\,d\mu\Big)^{\frac1{p_0}}.
\end{align}
 Note that $0<\epsilon<1$ yields $r<s$. Therefore,
\begin{align*}
\bigg(\fint_{B(x_0,2r)} \big|B_R^\delta(L)\big(\mathbf 1_{B(x_0,3r)} f\big)\big|^2\,d\mu\bigg)^{\frac12}
&\le C\left(\frac{\mu(B(x_0,2r))}{\mu(B(x_0,3s))}\right)^{\frac1{p_0}-\frac12}
\Big(\fint_{B(x_0,3r)} |f|^{p_0}\,d\mu\Big)^{\frac1{p_0}}\\
&\leq C\Big(\fint_{B(x_0,3r)} |f|^{p_0}\,d\mu\Big)^{\frac1{p_0}}.
\end{align*}
This proves  Lemma~\ref{Pro10}.
\end{proof}

In the sequel, we will prove Lemma~\ref{Lemma6}. To begin with, we define an operator by
	\begin{align*}
		\mathcal{A}_{j,k,R}(f)(x)
		&:=\sup_{0<r\leq\frac{2C_1}{2^kR}}
		\left(
		\fint_{B(x,r)}
		\left|\phi_{k,j}\left(\frac{\sqrt L}{R}\right)f(z)\right|^2
		\,d\mu(z)
		\right)^{1/2}.
	\end{align*}
	
	\begin{proof}[Proof of Lemma~\ref{Lemma6}]
		Fix $\rho=C_12^jR^{-1},j\geq-k$, and choose a sequence $\{x_m\}\subset X$ such that
		$d(x_m,x_\ell)>\rho$  for $m\neq \ell$ and
		$\sup_{x\in X}\inf_{\ell} d(x,x_\ell)\leq\rho.$
		Such a sequence exists since $X$ is separable.
		Next, let
		\begin{align*}
			E_1=\bar{B}(x_1,\rho),\quad
			E_m=\bar{B}(x_m,\rho)\setminus\bigcup_{\ell<m}\bar{B}(x_\ell,\rho),
			\  m\geq2.
		\end{align*}
		The sets $E_m$ are measurable and pairwise disjoint.  	$X=\bigcup_m E_m$, and 	$E_m\subseteq \bar{B}(x_m,\rho)$ for each $m$.
		Let $D_m=B(x_m,5\rho)$. Since the small balls $B(x_m,\rho/2)$ are pairwise disjoint, we have
		\begin{align*}
			K&=\sup_m \#\{\ell:d(x_m,x_\ell)\le10\rho\}
			\leq\sup_x
			\frac{\mu\big( B\bigl(x,(20+\frac12)\rho\big)\big)}{\mu(B(x,\rho/2))}
			\leq C(41)^n<\infty,
		\end{align*}
		which implies
		\begin{align*}
			\sum_m \1_{D_m}&\leq K.
		\end{align*}
		Set $U_m:=B(x_m,3\rho)$.
		For any $x\in E_m$, $j\geq -k$ and  $0<r\le\dfrac{2C_1}{2^kR}$, we have $r\leq 2\rho$ and
		\begin{align}\label{neweq31}
			B(x,r)&\subseteq U_m.
		\end{align}
		Therefore, by the finite propagation property \eqref{FS} and \eqref{FS2}, we have
		\begin{align}\label{neweq32}
			\1_{U_m}\phi_{k,j}\left(\frac{\sqrt L}{R}\right)\1_{D_m^c}&=0,
		\end{align}
		where we use the relation that
		$\operatorname{dist}(U_m,D_m^c)\geq 2C_12^{j}R^{-1}$  and ${\rm supp\  }K_{\phi_{k,j}(\sqrt{L}/R)}\subseteq \mathcal{D}_{2^{j+1}R^{-1}}$.
		
		\noindent Therefore, \eqref{neweq31} and \eqref{neweq32} give that, for any $x\in E_m$ and $0<r\le\dfrac{2C_1}{2^kR}\leq 2\rho$,
		\begin{align*}
			&\int_{B(x,r)}
			\left|\phi_{k,j}\left(\frac{\sqrt L}{R}\right)f\right|^2\,d\mu
			=\int_{B(x,r)}\left|\phi_{k,j}\left(\frac{\sqrt L}{R}\right)\Big(\1_{D_m}f\Big)\right|^2\,d\mu.
		\end{align*}
			Let $p_0\in[1,2]$ and let $f\in L^{p_0}(X)\bigcap L^{2}(X)$. Then for any $x\in E_m$, we have
		\begin{align*}
			\mathcal{A}_{j,k,R}(f)(x)
			&\le M_2\left(
			\phi_{k,j}\left(\frac{\sqrt L}{R}\right)\Big(\1_{D_m}f\Big)
			\right)(x),\quad x\in E_m.
		\end{align*}
By \eqref{DP}, $D_m$ can be covered by a uniformly bounded number of balls of radius $2^{j+1}R^{-1}$. Applying  \eqref{neweq25} on this cover and using the weak-type $(2,2)$ bound for $M_2$, we obtain
		\begin{align}\label{neweq0}
			&\mu\left\{x\in E_m:
			M_2\left(\phi_{k,j}\left(\frac{\sqrt L}{R}\right)\Big(\1_{D_m}f\Big)\right)(x)>\lambda\right\}\nonumber\\
			&\le C\lambda^{-2}
			\left\|\phi_{k,j}\left(\frac{\sqrt L}{R}\right)\Big(\1_{D_m}f\Big)\right\|_2^2\nonumber\\
			&\le C\lambda^{-2}
			\left[2^{-k\beta_n(p_0)}2^{-N(j+k)}
			\mu(D_m)^{\frac12-\frac1{p_0}}\|\1_{D_m}f\|_{p_0}\right]^2.
		\end{align}
		By \eqref{neweq0}, we have
		\begin{align}\label{neweq34}
			\nonumber&\mu\bigl(E_m\cap\{\mathcal{A}_{j,k,R}(f)(x)>\lambda\}\bigr)
			\nonumber\\
			\nonumber&\le\mu(E_m)^{1-\frac{p_0}2}
			\left[C\lambda^{-1}2^{-k\beta_n(p_0)-N(j+k)}
			\mu(D_m)^{\frac12-\frac1{p_0}}\|\1_{D_m}f\|_{p_0}
			\right]^{2\cdot\frac{p_0}2}\nonumber\\
			&\le C_{p_0}\lambda^{-p_0}2^{-[k\beta_n(p_0)+N(j+k)]p_0}
			\left(\frac{\mu(E_m)}{\mu(D_m)}\right)^{1-\frac {p_0}2}
			\|\1_{D_m}f\|_{p_0}^{p_0}.
		\end{align}
		Since $E_m\subseteq D_m$ and $1- p_0/2\geq 0$,
		\begin{align*}
			\text{RHS of \eqref{neweq34}}
			&\le C_{p_0}\lambda^{-p_0}2^{-k\beta_n(p_0)p_0}2^{-p_0N(j+k)}\|\1_{D_m}f\|_{p_0}^{p_0},
		\end{align*}
		which, combined with $X=\bigcup_m E_m$ and  the disjointness of $\{E_m\}$,  implies that
		\begin{align}\label{neweq33}
			\nonumber&\mu\Big\{x\in X:\mathcal{A}_{j,k,R}(f)(x)>\lambda\Big\}\\
			\nonumber&\le\sum_m\mu\Big\{x\in E_m:\mathcal{A}_{j,k,R}(f)(x)>\lambda\Big\}\\
			\nonumber&\le\sum_m C_{p_0}\lambda^{-p_0}2^{-p_0k\beta_n(p_0)}2^{-p_0N(j+k)}\|\1_{D_m}f\|_{p_0}^{p_0}\\
			&\le C_{p_0}K\lambda^{-p_0}2^{-p_0k\beta_n(p_0)}2^{-p_0N(j+k)}\|f\|_{p_0}^{p_0},
		\end{align}
		where we use  $\sum_m \1_{D_m}\leq K$ in the last step. This implies that $\mathcal{A}_{j,k,R}$ is of weak type $(p_0,p_0)$.
		
		Notice that $S_k^\delta(\lambda^2)=\sum_{j\geq -k}\phi_{k,j}(\lambda).$
		Thus, by the spectral theorem, Minkowski's inequality and the dominated convergence theorem, we have
		\begin{align}\label{neweq37}
			\nonumber \mathcal{A}_{k,R}(f)(x)
			&=\sup_{0<r\leq \frac{2C_1}{2^kR}}
			\left(
			\fint_{B(x,r)}
			\left|S_k^\delta\left(\frac{L}{R^2}\right)(f)(z)\right|^2
			\,d\mu(z)
			\right)^{\frac12}
			\\
			\nonumber &\le\sup_{0<r\leq \frac{2C_1}{2^kR}}\sum_{j\geq -k}
			\left(
			\fint_{B(x,r)}
			\left|\phi_{k,j}\left(\frac{\sqrt L}{R}\right)(f)(z)\right|^2
			\,d\mu(z)
			\right)^{\frac12}\\
			&\le\sum_{j\geq -k}\mathcal{A}_{j,k,R}(f)(x).
		\end{align}
		Take $v_j=2^{-j-k-1}$ so that $\sum_{j\ge -k}v_j=1$. If  $\mathcal{A}_{j,k,R}f(x)\le\lambda v_j$ for every $j$, then the sum $\sum_j\mathcal{A}_{j,k,R}f(x)$ does not exceed $\lambda$. Therefore, we have
		\begin{align*}
			\{x \in X:\mathcal{A}_{k,R}f(x)>\lambda\}
			&\subseteq\Bigg\{x\in X:\sum_{j\geq -k}\mathcal{A}_{j,k,R}f(x)>\lambda\Bigg\}\\
			&\subseteq\bigcup_{j\geq -k}\Bigg\{x\in X:\mathcal{A}_{j,k,R}f(x)>\lambda v_j\Bigg\}.
		\end{align*}
		Using \eqref{neweq33} and selecting $N= 2$, we  obtain that there exists a constant $C_{p_0}$ which is independent of  $R$ and $k$ such that 
		\begin{align}\label{neweq38}
			\nonumber  \mu\{x\in X:\mathcal{A}_{k,R}f(x)>\lambda\}
			&\le C_{p_0}\lambda^{-p_0}2^{-kp_0\beta_n(p_0)}\|f\|_{p_0}^{p_0}
			\sum_{j\ge -k}2^{-2(j+k)p_0}v_j^{-p_0}\\
			\nonumber  &=C_{p_0}\lambda^{-p_0}2^{-kp_0\beta_n(p_0)}\|f\|_{p_0}^{p_0}
			\sum_{j\ge -k}2^{p_0}2^{-(j+k)p_0}\\
			&=\frac{C_{p_0}2^{p_0}}{1-2^{-p_0}}\lambda^{-p_0}2^{-kp_0\beta_n(p_0)}\|f\|_{p_0}^{p_0}.
		\end{align}
		This finishes the proof of Lemma~\ref{Lemma6}.
	\end{proof}

	\section{Proof of Theorem~\ref{Thm11}}\label{sec:3}
	\setcounter{equation}{0}

	In this section, we prove Theorem~\ref{Thm11} by a sparse domination argument based on  Propositions~\ref{Pro4} and \ref{Pro3} and Lemma~\ref{Pro10}.
	\begin{proof}
		The proof has two steps.
		
		{\bf{ Step~1.}} By  \cite[Theorem~4.1]{HK2012}, we may choose a dyadic system with a cube $Q^0$
such that  $f,g$ are supported in $Q^0$ (and hence also in $6C_1Q^0$). 
		Let $\lambda_0:=\left(\fint_{6C_1Q^0}|f|^{p_0}d\mu(x)\right)^{\frac{1}{p_0}}$.
		For $p_0\in [1,2]$,   define a set  $E^0$  by
		$$E^0=\left\{x\in Q^0: \mathcal{B}_{R}^{\delta,\ast}(f)(x) + \mathcal{B}_{R}^{\delta,\ast\ast}(f)(x)+ M_{p_0}(f)(x)>\gamma\lambda_0\right\}.$$
By Proposition~\ref{Pro3},  $ \mathcal{B}_{R}^{\delta,\ast}$ and $ \mathcal{B}_{R}^{\delta,\ast\ast}$ are of weak type  $(p_0,p_0)$ for $\delta>\max\{\beta_n(p_0),0\}$. Then $\mu(E^0)\leq \frac{C}{\gamma}\mu(Q^0)$. So, if $\gamma$ is chosen large enough, then $E^0$ is a proper subset of $Q^0$. Consider a maximal dyadic covering of $E^0$.  There exists a maximal dyadic cube collection $ \{Q^1_j\}$ such that
		$E^0=\bigcup Q^1_j$, $\{Q^1_j\}_j$ are disjoint and $\widetilde{Q}^1_j\bigcap (E^0)^c\neq \emptyset, \forall j$ ($\widetilde{Q}^1_j$ is the parent of $Q^1_j$). Moreover,
		\begin{align}\label{eq1}
			& \sum_j\mu(Q^1_j)\leq \frac14\mu(Q^0).
		\end{align}
		We first estimate the integral over $Q^0\setminus E^0$.
		\begin{align}\label{eq2}
			\nonumber   &\Big|\int_{Q^0\setminus E^0} B_R^\delta(L)(f)(z)\bar{g}(z)d\mu(z)\Big|\\
			\nonumber   &\leq C \sup_{x\in Q^0 \setminus E^0}\mathcal{B}_R^{\delta,\ast\ast}(f)(x)\left(\fint_{6C_1Q^0}|g(z)|^2d\mu(z)\right)^{\frac12} \mu(Q^0) \\
			&\leq C  \left(\fint_{6C_1Q^0}|f(z)|^{p_0}d\mu(z)\right)^{\frac1{p_0}}    \left(\fint_{6C_1Q^0}|g(z)|^2d\mu(z)\right)^{\frac12} \mu(Q^0) .
		\end{align}
		We next estimate the integral over  $E^0$, which has been decomposed into  $\bigcup Q^1_j$.
		By Lemma~\ref{le2.1},  there exist  $x_j\in X$, $C_1\geq1$ and $\epsilon_j>0$ such that
		\begin{align}\label{bas1}
			B(x_j, R^{-1}\epsilon_j)\subseteq Q_j^1\subseteq B(x_j, C_1R^{-1}\epsilon_j).
		\end{align}
Set $r_j=C_1R^{-1}\epsilon_j$.
We may take $C_1$ so that $\operatorname{diam}(\widetilde Q_j^1)<r_j$ for every $j$.
By maximality, choose $y_j\in\widetilde Q_j^1\setminus E^0$ and  set $B_j=B(y_j,r_j)$.
Then $Q_j^1\subset B_j$, $3B_j\subset 6C_1Q_j^1 \subset 12C_1B_j$,  and $\mu(B_j)\leq C\mu(Q^1_j)$.
For the integral over $Q_j^1$, we split $B_R^\delta(L)(f)$ into two terms,
		$$ B_R^\delta(L)(f)
	=B_R^\delta(L)\Big(\mathbf{1}_{(6C_1Q^1_j)^c}f\Big)+B_R^\delta(L)\Big(\mathbf{1}_{6C_1Q^1_j}f\Big).$$
For the choice of $\epsilon_j$ in \eqref{bas1}, we obtain
$$
 \Big|\int_{Q_j^1} B_R^\delta(L)(\mathbf1_{(6C_1Q^1_j)^c}f)(z)
                    \bar{g}(z)\,d\mu(z)\Big|\le I_j+II_j,
$$
where
\begin{align*}
 I_j&=\Big|\int_{Q_j^1} B_{R,\epsilon_j}^\delta(L)(\mathbf1_{(6C_1Q_j^1)^c}f)\,
                        \overline g\,d\mu\Big|,\\
 II_j&=\Big|\int_{Q_j^1}
       \big(B_R^\delta(L)-B_{R,\epsilon_j}^\delta(L)\big)
                (\mathbf1_{(6C_1Q_j^1)^c}f)\,\overline g\,d\mu\Big|.
\end{align*}
For  $I_j$, write
$\mathbf1_{(6C_1Q_j^1)^c}f=\mathbf1_{(3B_j)^c}f-\mathbf1_{6C_1Q_j^1\setminus3B_j}f$.
On $B_j$, the $L^2$ average of $B_{R,\epsilon_j}^\delta(L)$ applied to the
first input is bounded by $\mathcal B_R^{\delta,*}(f)(y_j)$. Indeed, by the doubling property~\eqref{DP},
\begin{align*}
  \Big(\fint_{Q_j^1}  |B_{R,\epsilon_j}^\delta(L)(\mathbf1_{(3B_j)^c}f)|^2d\mu\Big)^{\frac12}\leq C \Big(\fint_{B(x_j,r_j)}|B_{R,\epsilon_j}^\delta(L)(\mathbf1_{(3B_j)^c}f)|^2d\mu\Big)^{\frac12}\leq  C\mathcal B_R^{\delta,*}(f)(y_j).
\end{align*}
For the second input, we use  Lemma~\ref{Pro10} if $0<\epsilon_j<1$. If $\epsilon_j\ge1$, set $\tilde{f}=\mathbf1_{6C_1Q_j^1\setminus3B_j}f$.  By Lemma~\ref{Pro2}, we have
\begin{align*}
  &\Big(\fint_{Q_j^1}  |B_{R,\epsilon_j}^\delta(L)(\mathbf1_{6C_1Q_j^1\setminus3B_j}f)|^2d\mu\Big)^{\frac12}\\
			&\leq C\sum_{\substack{\epsilon_j\geq1, 2^{k } \epsilon_j\leq1}}
2^{k\delta} \left(\fint_{B_j} \Big|S^\delta_{k}\left(\frac{L}{R^2}\right) \Big(\mathbf{1}_{12C_1B_j}\tilde{f}\Big)(y)\Big|^2d\mu(y)\right)^{\frac{1}{2}} \\
&\leq C 	\left(\fint_{12C_1B_j} |f|^{p_0}d\mu\right)^{\frac{1}{p_0}}\leq CM_{p_0}(f)(y_j)	.
\end{align*}
Hence, by H\"older's inequality  and the fact that $y_j\in \widetilde{Q}^1_j\setminus E^0$, we have
\begin{align}\label{eq3}
 \nonumber I_j&\le C\bigg( \mathcal B_R^{\delta,*}(f)(y_j)+  M_{p_0}(f)(y_j)\bigg)
       \Bigg(\fint_{Q_j^1}|g|^2\,d\mu\Bigg)^{\frac12}\mu(Q_j^1)\\
    &\le C\lambda_0\Bigg(\fint_{Q_j^1}|g|^2\,d\mu\Bigg)^{\frac12}\mu(Q_j^1).
\end{align}
In $II_j$, if $0<\epsilon_j\le1$, then $B_R^\delta(L)=B_{R,\epsilon_j}^\delta(L)$.
For $\epsilon_j>1$, the input $\mathbf1_{(6C_1Q_j^1)^c}f$ vanishes on $2B_j$. 
By  Proposition~\ref{Pro4}, for $k\leq 0, 2^k\epsilon_j>1$,
\begin{align*}
   &  \left(\fint_{B_j} \Big|S^\delta_{k}\left(\frac{L}{R^2}\right)\Big(\mathbf{1}_{(6C_1Q_j^1)^c}f\Big)(y)\Big|^2d\mu(y)\right)^{\frac{1}{2}}\leq C2^{-k\beta_n(p_0)}M_{p_0}(f)(y_j).
\end{align*}
Combining this  with H\"older's inequality and the doubling condition \eqref{DP}, we obtain
	\begin{align}\label{eq4}
			\nonumber II_j
			&\leq \sum_{\substack{\epsilon_j \geq2^{k } \epsilon_j\geq1}} 2^{k\delta} \left(\fint_{Q^1_j} \Big|S^\delta_{k}\left(\frac{L}{R^2}\right) \Big(\mathbf{1}_{(6C_1Q^1_j)^c}f\Big)(y)\Big|^2d\mu(y)\right)^{\frac{1}{2}} \left(\fint_{Q^1_j} |g(y)|^2d\mu(y)\right)^{\frac{1}{2}} \mu(Q^1_j)\\
			\nonumber &\leq C\sum_{k\leq 0} 2^{k(\delta - \alpha)} M_{p_0}(f)(y_j) \left(\fint_{Q^1_j} |g(y)|^2 d\mu(y)\right)^{\frac{1}{2}} \mu(Q^1_j)\\
			&\leq C\lambda_0\left(\fint_{Q^1_j} |g(y)|^2 d\mu(y)\right)^{\frac{1}{2}} \mu(Q^1_j),
		\end{align}
since $\delta>\alpha>\max\{\beta_n(p_0),0\}$ and $y_j\in\widetilde{Q}^1_j\setminus E^0$.
Summing $I_j+II_j$ over j and applying H\"older's inequality, we
		obtain the following estimate.
		\begin{align}\label{eq5}
			\nonumber\sum_{j} \Big(I_j+II_j \Big)
			&\leq C\left(\fint_{6C_1Q^0} |f(z)|^{p_0} d\mu(z)\right)^{\frac{1}{p_0}} \left(\sum_{j} \int_{Q^1_j} |g(z)|^2 d\mu(z)\right)^{\frac{1}{2}}\left( \sum_{j} \mu(Q^1_j)\right)^{\frac12}\\
			&\leq C\left(\fint_{6C_1Q^0} |f(z)|^{p_0}d\mu(z)\right)^{\frac{1}{p_0}} \left(\fint_{6C_1Q^0} |g(z)|^2d\mu(z)\right)^{\frac{1}{2}} \mu(Q^0).
		\end{align}
		The cubes $\{Q^1_j\}$ are pairwise disjoint and satisfy  \eqref{eq1}.
		Therefore,  we obtain $Q_{sparse}=\{Q^0\}\bigcup\{Q^1_j:Q^1_j\subseteq E^0$ maximal dyadic cube$\}$ such that
		\begin{align*}
			\Big|\Big\langle B_R^{\delta}(L)(f),g \Big\rangle\Big|&\leq C\left(\fint_{6C_1Q^0}|f(x)|^{p_0}d\mu(x)\right)^{\frac1{p_0}}\left(\fint_{6C_1Q^0}|g(x)|^{2}d\mu(x)\right)^{\frac12}\mu(Q^0)\\
			&\quad +
			\left| \sum_{j}\int_{Q^1_j} B_R^\delta(L)(\mathbf{1}_{6C_1Q^1_j}f)(z)\bar{g}(z)d\mu(z)\right| .
		\end{align*}

		{\bf{Step~2.}}
		We now iterate Step~1 on each child cube. We will use the first step to handle the following terms, which are of the same form as $\langle B_R^{\delta}(L)(f),g\rangle$:
		$$      \int_{Q^1_j} B_R^\delta(L)\Big(\mathbf{1}_{6C_1Q^1_j}f\Big)(z)\bar{g}(z)d\mu(z),\ \forall  j.  $$
		We apply Step $1$ to the corresponding local term $\int_{Q^1_j} B_R^\delta(L)(f_j)(z)\bar{g}_j(z)d\mu(z)$, where $f_j,g_j$ are supported in $6C_1Q_j^1$. 		Iterating this procedure yields a family of dyadic cubes  $\{Q\}$   such that
		\begin{align*}
			\Big|\Big\langle B_R^{\delta}(L)(f),g\Big\rangle\Big|&\leq C\sum_{Q\in \mathcal{S}}\left(\fint_{6C_1Q}|f(x)|^{p_0}d\mu(x)\right)^{\frac1{p_0}}\left(\fint_{6C_1Q}|g(x)|^{2}d\mu(x)\right)^{\frac12}\mu(Q).
		\end{align*}

		At the $k$-th step, for each $j$, the   cube $Q^{k}_j$ is selected inside a cube $Q_{m}^{k-1}$ for some $m$. Moreover,
		\begin{align}\label{nnnna}
 \sum_{j:Q^{k}_j\subseteq Q_{m}^{k-1}}\mu(Q^{k}_j)\leq \frac14\mu(Q_{m}^{k-1})\ \  \mathrm{for}\  \mathrm{every}\ m,
 \end{align}
	which implies that  $\mathcal{S}=\{Q\}$ is a sparse collection of dyadic cubes.

By the $L^2$ bounds of $B_R^\delta(L)$ and \eqref{nnnna}, the remainder term tends to zero as $k\to\infty$.

		This completes the proof of Theorem~\ref{Thm11}.
	\end{proof}


	\section{Proof of Theorem~\ref{Pro5}}\label{sec:4}
	\setcounter{equation}{0}
	
	In this section we prove Theorem~\ref{Pro5} by using weak-type bounds for two
	maximal operators, off-diagonal estimates for $S_k^\delta\big( {L}/{R^2}\big)$, and
	interpolation. To do it, we  begin with two lemmas.
	
	\begin{lemma}\label{Pro6}
		Assume $p_L\in(1,2)$.
		Assume that the operator $L$  satisfies the finite propagation speed condition \eqref{FS} and  the Stein-Tomas restriction-type condition $(\mathrm{ST}^2_{p_0,2})$ for some  $p_0 \in (1,p_L]$. Let $p,q\in[p_0,p_0']$ with $0\le\frac1p-\frac1q\le\frac1{p_0}-\frac12$.
		For any $k\le0$ such that $2^k\epsilon \ge1$,
		and for all $x_0\in X$, we have for any arbitrarily large exponent $N$
		\begin{align*}
			&\left(
			\fint_{B(x_0,C_1R^{-1}\epsilon )}
			\left| S_k^\delta\left(\frac{L}{R^2}\right)
			\left( \1_{B(x_0,2C_1R^{-1}\epsilon )^c}f\right)(y) \right|^q \,d\mu(y)\right)^{\frac1q}\\
			&\leq C_N2^{-k\delta_n(p_0)} \sum_{j\geq -k, 2^{j+2}\geq 2C_1\epsilon}  2^{-(j+k)N} \left( \fint_{B(x_0,2^{j+2}R^{-1})}|f|^{p}d\mu \right)^{\frac{1}{p}}.
		\end{align*}
	\end{lemma}
	
	We define two associated maximal operators as follows.
	$$\mathcal{B}_{R,q}^{\delta,\ast}(f)(x)=\sup_{\substack{d(x,y)<C_1R^{-1}\epsilon,\\\epsilon>0}}\left(\fint_{ B(y,C_1R^{-1}\epsilon)}|B_{R,\epsilon}^{\delta}(L)(\mathbf{1}_{B(x,3C_1R^{-1}\epsilon)^c}f)(z)|^qd\mu(z)\right)^{\frac{1}{q}},$$
	$$\mathcal{B}_{R,q}^{\delta,\ast\ast}(f)(x)=\sup_{\substack{d(x,y)<C_1R^{-1}\epsilon, \\\epsilon>0}}\left(\fint_{B(y,C_1R^{-1}\epsilon)}
	|B_{R,\epsilon}^{\delta}(L)(f)(z)|^qd\mu(z)\right)^{\frac{1}{q}}.$$
	
	\begin{lemma}\label{Pro7}
		Assume that the operator  $L$  satisfies the finite propagation speed condition  \eqref{FS} and  the Stein-Tomas restriction-type condition $(\mathrm{ST}^2_{p_0,2})$ for some  $p_0 \in (1,p_L]$. Let $p,q\in[p_0,p_0']$ with $0\le\frac1p-\frac1q\le\frac1{p_0}-\frac12$.
		Then for every $\delta > \delta_n(p_0)$,  the maximal operators $\mathcal{B}_{R,q}^{\delta,*}$ and $\mathcal{B}_{R,q}^{\delta,**}$ are of weak type  $(p,p)$.
	\end{lemma}

	\subsection{Proof of Theorem~\ref{Pro5}}
Choose  $Q^0$ containing the supports of  $f$ and $g$.
 Assume that
$$0\leq \frac1p-\frac1{q'}  =\frac1p+\frac1q -1 \leq \frac{1}{p_L}-\frac12.$$ By Lemma~\ref{Pro7}, $\mathcal{B}_{R,q'}^{\delta,\ast}$ and $\mathcal{B}_{R,q'}^{\delta,\ast\ast}$ are of weak type $(p,p)$  for $\delta>\delta_n(p_L)$. Let $\lambda:=\left(\fint_{6C_1Q^0}|f|^{p}d\mu(x)\right)^{\frac{1}{p}}$. Choose a large $\gamma$ and  define a set  $E^0$  by
		$$E^0=\left\{x\in Q^0: \mathcal{B}_{R,q'}^{\delta,\ast}(f)(x) + \mathcal{B}_{R,q'}^{\delta,\ast\ast}(f)(x)+ M_{p}(f)(x)>\gamma\lambda\right\}.$$
		By Whitney decomposition, there is a maximal dyadic cube collection $ \{Q^1_j\}$ such that
		$$\sum_{j}\mu(Q^1_j)\leq\frac{1}{4}\mu(Q^0).$$
		Arguing as in the derivation of \eqref{eq2}, we obtain the following estimate.
		\begin{align*}
			\nonumber   \Big|\int_{Q^0\setminus E^0} B_R^\delta(L)(f)(z)\bar{g}(z)d\mu(z)\Big|&\leq C\sup_{x\in Q^0 \setminus E^0}\mathcal{B}_{R,q'}^{\delta,\ast\ast}(f)(x)\left(\fint_{6C_1Q^0}|g(z)|^qd\mu(z)\right)^{\frac1q} \mu(Q^0) \\
			&\leq C  \left(\fint_{6C_1Q^0}|f(z)|^{p}d\mu(z)\right)^{\frac1{p}}    \left(\fint_{6C_1Q^0}|g(z)|^qd\mu(z)\right)^{\frac1q} \mu(Q^0) .
		\end{align*}
Choose  $y_j\in \widetilde{Q}^1_j\setminus E^0$  as in the proof of Theorem~\ref{Thm11}.
Arguing as in the derivation of \eqref{eq3} and \eqref{eq4}, we apply Lemmas~\ref{Pro6}-\ref{Pro7}  to obtain the following bound.
		\begin{align*}
			\nonumber \sum_j\left(I_j +II_j\right) &\leq C\sum_j\left( \mathcal{B}_{R,q'}^{\delta, *} (f)(y_j) + M_{p}(f)(y_j)\right)\left(\fint_{ Q^1_j} |g(z)|^{q} d\mu(z)\right)^{\frac{1}{q}} \mu(Q^1_j) \\
			&\leq C\left(\fint_{ 6C_1Q^0} |f(z)|^{p} d\mu(z)\right)^{\frac{1}{p}} \left(\sum_j\int_{ Q^1_j} |g(z)|^{q} d\mu(z)\right)^{\frac{1}{q}} \left(\sum_j\mu(Q^1_j)\right)^{\frac1{q'}}\\
			&\leq C\left(\fint_{6C_1Q^0} |f(z)|^{p}d\mu(z)\right)^{\frac{1}{p}} \left(\fint_{6C_1Q^0} |g(z)|^{q}d\mu(z)\right)^{\frac{1}{q}} \mu(Q^0).
		\end{align*}
		Set $Q_{sparse}=\{Q^0\}\bigcup\{Q^1_j \}$. The preceding estimates give the following bound.
		\begin{align*}
			\Big|\Big\langle B_R^{\delta}(L)(f),g\Big\rangle\Big|&\leq C\left(\fint_{6C_1Q^0}|f(x)|^{p}d\mu(x)\right)^{\frac1{p}}\left(\fint_{6C_1Q^0}|g(x)|^{q}d\mu(x)\right)^{\frac1{q}}\mu(Q^0)\\
			&\quad +
			\left| \sum_{j}\int_{Q^1_j} B_R^\delta(L)\Big(f\mathbf{1}_{6C_1Q^1_j}\Big)(z)\bar{g}(z)d\mu(z)\right| .
		\end{align*}
		As in Step~2  of the proof of Theorem~\ref{Thm11}, we obtain  a   sparse family $\mathcal S$ of dyadic cubes  such that
		\begin{align*}
			\left|\left\langle B_R^\delta(L)(f),g\right\rangle\right|
			&\leq
			C\sum_{Q\in\mathcal{S}}\left(\fint_{6C_1Q}|f(x)|^{p}d\mu(x)\right)^{\frac1{p}}\left(\fint_{6C_1Q}|g(x)|^{q}d\mu(x)\right)^{\frac1q}\mu(Q),
		\end{align*}
		where $1\leq\frac1p+\frac1q \leq \frac{1}{p_L}+\frac12$ and $p,q\in[p_L,p_L']$.
		
		Assuming Lemmas~\ref{Pro6}-\ref{Pro7}, this completes the proof of
		Theorem~\ref{Pro5}.
	
	\medskip

	\subsection{Proof of Lemma~\ref{Pro6}} 	
		We prove Lemma~\ref{Pro6} in two steps.
		
		\noindent\textbf{Step~1.} Assume that  $\frac1p-\frac1q=\frac1{p_0}-\frac12$.
		By $\mathrm{(ST^2_{p_0,2})}$, \eqref{neweq1} also holds with $W_j$  replaced by $2W_j$, which gives
		\begin{align}\label{neweq57}
			\left\|
			\phi_{k,j}\left(\frac{\sqrt L}{R}\right) \1_{2W_j}\right\|_{p_0\to 2}
			&\leq C2^{-(k+j)N}2^{-k\delta_n(p_0)}\mu(W_j)^{-\left(\frac1{p_0}-\frac12\right)}.
		\end{align}
		By the finite speed of propagation property \eqref{FS},  $\supp K_{\phi_{k,j}(\sqrt{L}/R)}\subseteq \{(x,y)\in X\times X:d(x,y)\leq 2^{j+1}R^{-1}\}$. Consequently, we obtain
		\begin{align}\label{neweq590}
			\1_{W_j} \phi_{k,j}\left(\frac{\sqrt L}{R}\right) =\1_{W_j} \phi_{k,j}\left(\frac{\sqrt L}{R}\right)\1_{2W_j} .
		\end{align}
		Combining \eqref{neweq57}-\eqref{neweq590} with  self-adjointness of  $\phi_{k,j}\left(\frac{\sqrt L}{R}\right)$ and duality, we obtain
		\begin{align*}
			\left\|   \phi_{k,j}\left(\frac{\sqrt L}{R}\right) \1_{W_j}\right\|_{2\to p_0'}
			&\leq \left\|  \1_{W_j} \phi_{k,j}\left(\frac{\sqrt L}{R}\right)\1_{2W_j} \right\|_{p_0\to 2}\\
			&\leq C2^{-(k+j)N}2^{-k\delta_n(p_0)}\mu(W_j)^{-\left(\frac1{p_0}-\frac12\right)}.
		\end{align*}
		Interpolating the preceding $L^2 \to L^{p_0'}$  estimate with the $L^{p_0}\to  L^2$ estimate in \eqref{neweq1} gives
		\begin{align}\label{neweq58}
			\left\|\phi_{k,j}\!\left(\frac{\sqrt L}{R}\right)\1_{W_j}\right\|_{p\to q}
			&\le
			C2^{-(k+j)N}2^{-k\delta_n(p_0)}\mu(W_j)^{-\left(\frac1p-\frac1q\right)},
		\end{align}
		where $\frac1p=\frac{\theta}{p_0}+\frac{1-\theta}{2}$ and
		$\frac1q=\frac{\theta}{2}+\frac{1-\theta}{p_0'}$.
		
		\medskip
		\noindent\textbf{Step~2.} For $p,q\in [p_0, p_0']$ and   $0\le\frac1p-\frac1q\le\frac1{p_0}-\frac12$,
		by \eqref{neweq58}, the finite speed propagation property \eqref{FS} and H\"older's inequality, we have
		\begin{align}\label{neweq56}
			\nonumber \left\|\phi_{k,j}\!\left(\frac{\sqrt L}{R}\right)\1_{W_j}\right\|_{p\to q}
			&=\left\|\1_{2W_j}\phi_{k,j}\!\left(\frac{\sqrt L}{R}\right)\1_{W_j}\right\|_{p\to q}\\
			&\leq C2^{-(k+j)N}2^{-k\delta_n(p_0)}
			\mu(W_j)^{-\left(\frac1p-\frac1q\right)}.
		\end{align}
		Arguing as in the derivation of \eqref{pro401} and using \eqref{neweq56} and  $2^k\epsilon \ge1$ and $2^{j+2}\geq 2C_1\epsilon$, we obtain
		\begin{align}\label{neweq59}
			\nonumber & \left(\fint_{B(x_0,C_1R^{-1}\epsilon)}\left| \phi_{k,j}\left(\frac{\sqrt{L}}{R}\right)
			\left(\mathbf{1}_{B(x_0,2^{j+2}R^{-1})}f \right)(y)\right|^q d\mu(y)\right)^{\frac1q}\\
			\nonumber&\leq C(2^{k}\epsilon)^{-\frac{n}{q}}  2^{-k\delta_n(p_0)}2^{-(j+k)(N-\frac{n}q)} \Bigg( \fint_{B(x_0,2^{j+2}R^{-1})}|f|^{p}d\mu \Bigg)^{\frac{1}{p}} \\
			& \leq C2^{-k\delta_n(p_0)}2^{-(j+k)(N-\frac{n}q)} \Bigg( \fint_{B(x_0,2^{j+2}R^{-1})}|f|^{p}d\mu \Bigg)^{\frac{1}{p}}.
		\end{align}
		Arguing as in the derivation of  \eqref{pro400}  and using  \eqref{neweq59}, we obtain, for $p,q\in[p_0,p_0']$ and $0\le\frac1p-\frac1q\le\frac1{p_0}-\frac12$,		
		\begin{align*}
			&\left(
			\fint_{B(x_0,C_1R^{-1}\epsilon )}
			\left|
			S_k^\delta\left(\frac{L}{R^2}\right)
			\left(     \1_{B(x_0,2C_1R^{-1}\epsilon )^c}f   \right)(y) \right|^q \,d\mu
			\right)^{\frac1q}\\
& \leq C2^{-k\delta_n(p_0)} \sum_{j\geq -k, 2^{j+2}\geq 2C_1\epsilon}  2^{-(j+k)N} \left( \fint_{B(x_0,2^{j+2}R^{-1})}|f|^{p}d\mu \right)^{\frac{1}{p}}.
		\end{align*}
		This finishes the proof of Lemma~\ref{Pro6}.

 \medskip
	
		\subsection{Proof of Lemma~\ref{Pro7}} 	
	We first establish an auxiliary estimate for the proof of Lemma~\ref{Pro7}. Assume   $L$  satisfies the finite propagation speed condition  \eqref{FS} and  the Stein-Tomas restriction-type condition $(\mathrm{ST}^2_{p_0,2})$ for some  $p_0 \in (1,p_L]$.
	
	\begin{lemma}\label{newpro1}
Assume the hypotheses of  Lemma~\ref{Pro7}. Let $p,q\in[p_0,p_0']$ and $0\leq\frac1p-\frac1q\leq\frac1{p_0}-\frac12$.
		For every $\alpha>\delta_n(p_0)$, $x_0 \in X, R > 0, k\leq 0$,  and $\epsilon\geq 1$ with $2^k \epsilon \leq 1$, we have
		\begin{align}
			\left(\fint_{B(x_0,2C_1R^{-1}\epsilon )}\left|S_k^\delta\left(\frac{L}{R^2}\right)
			\left(\mathbf{1}_{B(x_0,3C_1R^{-1}\epsilon )}f\right)\right|^q\,d\mu\right)^{\frac1q}
			&\leq
			C2^{-k\alpha}\left(\fint_{B(x_0,3C_1R^{-1}\epsilon )}|f|^p\,d\mu\right)^{\frac1p}.\notag
		\end{align}
	\end{lemma}
	\begin{proof}[Proof of Lemma~\ref{newpro1}]
		
		Set $r:=C_1R^{-1}\epsilon $.
		By \eqref{neweq51}, \eqref{neweq52}   and \eqref{DP}, we obtain
		\begin{align}\label{neweq525}
			\left\|\1_{B(x_0,2r)}S_k^\delta\left(\frac{L}{R^2}\right)
			\1_{B(x_0,3r)}\right\|_{p_0\to2}
			&\leq C2^{-k\delta_n(p_0)}
			\mu(B(x_0,r))^{-a_{p_0}},
		\end{align}
		and
		\begin{align}
			\left\|\1_{B(x_0,3r)}S_k^\delta\left(\frac{L}{R^2}\right)
			\1_{B(x_0,2r)}\right\|_{p_0\to2}
			&\leq C2^{-k\delta_n(p_0)}
			\mu(B(x_0,r))^{-a_{p_0}}.\notag
		\end{align}
		By duality, the latter estimate yields
		\begin{align}\label{neweq53}
			\left\|\1_{B(x_0,2r)}
			S_k^\delta\left(\frac{L}{R^2}\right)\1_{B(x_0,3r)}
			\right\|_{2\to p_0'}
			&\leq C2^{-k\delta_n(p_0)}
			\mu(B(x_0,r))^{-a_{p_0}}.
		\end{align}
		Interpolating between  \eqref{neweq525} and \eqref{neweq53} yields
		\begin{align}\label{neweq54}
			\left\|\1_{B(x_0,2r)}
			S_k^\delta\left(\frac{L}{R^2}\right)\1_{B(x_0,3r)}\right\|_{p\to q}
			&\leq C2^{-k\delta_n(p_0)}
			\mu(B(x_0,r))^{-\left(\frac1p-\frac1q\right)}.
		\end{align}
		Here $\frac1p=\frac{\theta}{p_0}+\frac{1-\theta}{2}$
		and $\frac1q=\frac{\theta}{2}+\frac{1-\theta}{p_0'}$, which imply
		$\frac1p-\frac1q=\frac1{p_0}-\frac12$.

		If $0\leq\frac1p-\frac1q\leq\frac1{p_0}-\frac12$ and $p,q\in[p_0,p_0']$,
		then by \eqref{neweq54} and H\"older's inequality, we have
		\begin{align}\label{neweq55}
			\left\|\1_{B(x_0,2r)}S_k^\delta\left(\frac{L}{R^2}\right)
			\1_{B(x_0,3r)}\right\|_{p\to q}
			&\leq C2^{-k\delta_n(p_0)}\mu(B(x_0,r))^{-\left(\frac1p-\frac1q\right)}.
		\end{align}
		Combining \eqref{neweq55} with  condition \eqref{DP}, if $\alpha>\delta_n(p_0)$, we obtain that there exists a constant $C$ which is independent of $R,\epsilon$ such that
		\begin{align}
			\left(
			\fint_{B(x_0,2r)}
			\left|S_k^\delta\left(\frac{L}{R^2}\right)
			\left(\mathbf{1}_{B(x_0,3r)}f\right)(y)
			\right|^q\,d\mu(y)\right)^{\frac1q}
			&\leq C2^{-k\alpha}\left(\fint_{B(x_0,3r)}|f|^p\,d\mu\right)^{\frac1p}.\notag
		\end{align}
		This finishes the proof of Lemma~\ref{newpro1}.
	\end{proof}
\begin{lemma}\label{Pro11}
Let $0<\epsilon<1$ and $1< p_0\le p_L$. Assume $p,q\in[p_0,p_0']$ and $0\leq\frac1p-\frac1q\leq\frac1{p_0}-\frac12$. Then for any $x_0\in X$,
$$
\bigg(\fint_{B(x_0,2C_1R^{-1}\epsilon)} \big|B_R^\delta(L)\big(\mathbf 1_{B(x_0,3C_1R^{-1}\epsilon)} f\big)\big|^q\,d\mu\bigg)^{\frac1q}
\leq C\left(\fint_{B(x_0,3C_1R^{-1}\epsilon)}|f(z)|^{p} d\mu(z)\right)^{\frac1{p}}.
$$
\end{lemma}	
\begin{proof}[Proof of Lemma~\ref{Pro11}]
Set $r=C_1R^{-1}\epsilon$ and $s=C_1R^{-1}$. Applying \eqref{eq10_1}
with the input and output cutoffs interchanged and taking the adjoint, we obtain
\begin{align*}
\bigg(\int_{B(x_0,2r)} \big|B_R^\delta(L)\big(\mathbf 1_{B(x_0,3r)} f\big)\big|^{p_0'}\,d\mu\bigg)^{\frac1{p_0'}}
&\le C\mu(B(x_0,3s))^{-(\frac{1}{p_0}-\frac12)}
\Big(\int_{B(x_0,3r)} |f|^{2}\,d\mu\Big)^{\frac1{2}}.
\end{align*}
Interpolating this estimate with \eqref{eq10_1} and applying H\"older's inequality, we  obtain
\begin{align*}
\bigg(\int_{B(x_0,2r)} \big|B_R^\delta(L)\big(\mathbf 1_{B(x_0,3r)} f\big)\big|^{q}\,d\mu\bigg)^{\frac1{q}}
&\le C\mu(B(x_0,3s))^{-(\frac1p-\frac1q)}
\Big(\int_{B(x_0,3r)} |f|^{p}\,d\mu\Big)^{\frac1{p}},
\end{align*}
where $p,q$ are in the stated range.

Therefore, Lemma~\ref{Pro11} follows from the preceding inequality, \eqref{DP}  and $r<s$.
\end{proof}

	To prove weak-type bounds for $\mathcal{B}_{R,q}^{\delta,\ast}$ and $\mathcal{B}_{R,q}^{\delta,\ast\ast}$, we introduce
	two related maximal operators.
	\begin{align*}
		\widetilde{\mathcal{A}}^q_{k,R}(f)(x)
		&=\sup_{0<r\leq \frac{2C_1}{2^kR}}
		\left(\fint_{B(x,r)}
		\left|S_k^\delta\left(\frac{L}{R^2}\right)(f)(z)\right|^q
		\,d\mu(z)\right)^{\frac1q},
	\end{align*}
	and
	\begin{align*}
		\widetilde{\mathcal{A}}^q_{j,k,R}(f)(x)
		&=\sup_{0<r\leq \frac{2C_1}{2^kR}}
		\left(\fint_{B(x,r)}
		\left|\phi_{k,j}\left(\frac{\sqrt{L}}{R}\right)(f)(z)\right|^q
		\,d\mu(z)\right)^{\frac1q}.
	\end{align*}

	\begin{proof}[Proof of Lemma~\ref{Pro7}]
		We first prove weak-type $(p,p)$ bounds for $\widetilde{\mathcal{A}}^q_{k,R}$ and $\widetilde{\mathcal{A}}^q_{j,k,R}$ in the stated range.
		
		Decompose $X$ as in the proof of   Lemma~\ref{Lemma6} and obtain the following pointwise bound.
		\begin{align}
			\widetilde{\mathcal{A}}_{j,k,R}^q(f)(x)
			&\leq M_q\left(  \phi_{k,j}\left(\frac{\sqrt{L}}{R}\right)  \Big(\1_{D_m}f\Big)\right)(x),\forall \ x\in E_m.\notag
		\end{align}
		Combining \eqref{neweq56} with the weak-type $(q,q)$ bound for  $\mathcal{M}_q$ gives
		\begin{align*}
			\mu\left\{  x\in E_m:  \widetilde{\mathcal{A}}_{j,k,R}^qf(x)>\lambda
			\right\}&\leq   C\lambda^{-q}
			\left\|  \phi_{k,j}\left(\frac{\sqrt{L}}{R}\right)  (\1_{D_m}f)\right\|_q^q\\
			&\leq C\lambda^{-q}\left[ 2^{-k\delta_n(p_0)}  2^{-M(j+k)}
			\mu(D_m)^{\frac1q-\frac1p}  \|\1_{D_m}f\|_p\right]^q.\notag
		\end{align*}
		Arguing as in the derivation of   \eqref{neweq34}, we have
		\begin{align}
			&\mu\left(
			E_m\cap
			\left\{   \widetilde{\mathcal{A}}_{j,k,R}^q(f)(x)>\lambda \right\}\right)\notag\\
			&\leq C\left(\frac{\mu(E_m)}{\mu(D_m)}\right)^{1-\frac pq}
			\left[  \lambda^{-1}  2^{-k\delta_n(p_0)}  2^{-M(j+k)}
			\|\1_{D_m}f\|_p\right]^{q\cdot\frac pq}\notag\\
			&\leq
			C\lambda^{-p}2^{-kp\delta_n(p_0)}2^{-pM(j+k)}\|\1_{D_m}f\|_p^p,\notag
		\end{align}
		where, in the last inequality, we use $p\le q$.
		
		Arguing as in \eqref{neweq33}-\eqref{neweq38}, we obtain weak-type $(p,p)$ bounds for $\widetilde{\mathcal{A}}^q_{j, k,R}$ and $\widetilde{\mathcal{A}}^q_{k,R}$. By Lemma~\ref{newpro1} and Lemma~\ref{Pro11}, we have $\mathcal{B}_{R,q}^{\delta,*}f\leq \mathcal{B}_{R,q}^{\delta,**}f+CM_p(f)$. The argument used to prove \eqref{neweq36} also gives the following
		pointwise bound.
		\begin{align}\label{neweq71}
			\mathcal{B}_{R,q}^{\delta,**}f(x)
			\le C\sum_{k\le0}2^{k\delta}\widetilde{\mathcal{A}}_{k,R}^qf(x).
		\end{align}
				Combining this with the weak-type $(p,p)$ bound for $\widetilde{\mathcal{A}}^q_{k,R}$
		and the final argument in  Proposition~\ref{Pro3}, we obtain weak-type $(p,p)$  bounds for  $ \mathcal{B}_{R,q}^{\delta,*}$ and   $\mathcal{B}_{R,q}^{\delta,**}$ in the stated range.
		\end{proof}

	This proves Lemma~\ref{Pro7} and hence completes   the proof of Theorem~\ref{Pro5}.

	\medskip

	\section{Proof of Theorem~\ref{Pro8}}\label{sec:5}
	\setcounter{equation}{0}

 We first
  recall the definitions of the Muckenhoupt weights and reverse
	H\"older classes.
	For $1<p<\infty$, a locally integrable  function $w$: $X\to(0,\infty)$ belongs to $A_p$   if
	$$
	[w]_{A_p}=\sup_B
	\left(\frac1{\mu(B)}\int_B w\,d\mu\right)
	\left(\frac1{\mu(B)}\int_B w^{-\frac1{p-1}}\,d\mu\right)^{p-1}<\infty,
	$$
	and $w\in A_1$ if
	$$[w]_{A_1}:=\sup_B
	\left(\frac1{\mu(B)}\int_B w\,d\mu\right)
	\left(\mathrm{ess\ inf}_{x\in B} w(x)\right)^{-1}<\infty.
	$$
	For $1<q<\infty$, we say a locally integrable  function $w$ is an $RH_q$ weight if
	$$
	[w]_{\RH_q}=\sup_B
	\frac{\bigl(\mu(B)^{-1}\int_Bw^q\,d\mu\bigr)^{\frac1q}}
	{\mu(B)^{-1}\int_Bw\,d\mu}<\infty.
	$$
	
	
	
	The sparse bounds for Bochner-Riesz means yield weighted and
	vector-valued estimates.
	
	\begin{proof}[Proof of Theorem~\ref{Pro8}]
		Applying  \cite[Proposition 6.4]{BFP2016} to the  bilinear estimate \eqref{importeq1} in the corresponding
		ranges of $p$ and the adjoint form  yields \eqref{Pro8_1} and \eqref{Pro8_2}.

To prove \eqref{Pro8_3}, set $s=4p_0/(p_0+2)$ and let $s'$ be its conjugate exponent. If $w^{2p_0/(2-p_0)}\in A_2$, then by \cite[Lemma~6.3]{BFP2016}  the weights $w^{s/2}$ and $w^{s'/2}$ satisfy the hypotheses of \eqref{Pro8_1} at $s$ and \eqref{Pro8_2} at $s'$, respectively. Interpolating the two bounds at $\theta=1/2$ gives  \eqref{Pro8_3}.
		
	\end{proof}
	Similarly, we use \cite[Proposition 6.4]{BFP2016} and  the $(p,q')$ sparse bounds in  Theorem~\ref{Pro5}, and we obtain the weighted estimates:
	\begin{corollary}\label{Pro9}
		
		Assume that  $L$ satisfies  \eqref{FS}  and  the restriction-type condition $(\textcolor{red}{\mathrm{ST}^2_{p_L,2}})$. Let $p_L\in(1,2)$, and let $p,q\in (p_L,p_L')$ with $0<\frac1p-\frac1q\leq \frac{1}{p_L}-\frac12$ and $\delta > \delta_n(p_L)$.  If $p < r < q$, then
		\begin{align}\label{Pro9_1}
			\| B^\delta_R(L) \|_{L^r(w) \to L^r(w)} \leq C \big([w]_{A_{r/p}} [w]_{RH_{(q/r)'}}\big)^\alpha
		\end{align}
		holds for every $w\in A_{r/p} \cap RH_{(q/r)'}$, with $\alpha = \max\{1/(r-p), (q-1)/(q-r)\}$ and $C := C(n,\delta,p,r,q)$.
		On the other hand, if $q' < r< p'$, then
		\begin{align}\label{Pro9_2}
			\| B^\delta_R(L) \|_{L^r(w) \to L^r(w)} \leq C \big([w]_{A_{r/q'}} [w]_{RH_{(p'/r)'}}\big)^\alpha
		\end{align}
		holds for every $w\in A_{r/q'} \cap RH_{(p'/r)'}$, with $\alpha = \max\{1/(r-q'), (p'-1)/(p'-r)\}$.
	\end{corollary}
	
	Applying the extrapolation theorem \cite[Theorem~4.9]{AM2007} to Corollary~\ref{Pro9} yields the following vector-valued estimates.
	
	\begin{corollary}
		Assume that the operator $L$ satisfies the finite speed of propagation \eqref{FS}  and  the Stein-Tomas restriction-type condition $(\textcolor{red}{\mathrm{ST}^2_{p_L,2}})$ for $p_L\in (1,2)$. Let $p,q\in(p_L,p_L')$ satisfy $|\frac1p-\frac1q|<\frac{1}{p_L}-\frac12$, and suppose that  $\delta > \delta_n(p_L)$. Then
		$B^\delta_R(L)$ satisfies an $L^p(\ell^q)$ estimate, that is,  for every $R>0$ and every $\{f_j\}_{j\geq 1}\in L^p(X;\ell^q)$,
$$
\Bigg\|  \Bigg(\sum_{j=1}^{\infty}|B_R^\delta(L)f_j|^q\Bigg)^{\frac1q} \Bigg\|_{L^p} \leq C \Bigg\| \Bigg(\sum_{j=1}^{\infty}|f_j|^q\Bigg)^{\frac1q} \Bigg\|_{L^p},
$$
where $C$ is independent of $R$.
	\end{corollary}
	
	
	\medskip
	
	At the end of this section, we illustrate our results with several examples.     Theorems~\ref{Thm11}-\ref{Pro8} apply to a wide range of operators, including  Schr\"odinger operators with inverse-square potential, scattering operators and   Schr\"odinger operators on asymptotically conic manifolds.

	\medskip
\noindent
	{{\rm \bf 1). Schr\"odinger operators with inverse-square potentials.}}
	Let $n>2$ and  $X=\RR^n$ with Lebesgue measure $dx$. Let $V(x)=c|x|^{-2}$ with $c>0$ and
	$$
	L_V=-\Delta+V(x).
	$$

	The operator $L_V$ satisfies \eqref{FS} and  the Stein-Tomas restriction-type property~\eqref{ST} for all $p\in[1,2n/(n+2)]$ by \cite[III]{COSY2016}.
	

	\medskip
	\noindent
	{{\rm \bf 2). Scattering operators.}}
	Let $X=\RR^3$ and  $d\mu=dx$, where $d x$ is the Lebesgue measure.  Let
	$$L_S=-\Delta_3+V(x)=-(\partial_1^2+\partial_2^2+\partial_3^2)+V(x),$$
	where $V(x)\geq 0$ is a real-valued measurable function satisfying the following conditions.
	\begin{align*}
		\frac{1}{4\pi} \sup_{x\in\RR^3}\int_{\RR^3}\frac{V(y)}{|x-y|}dy<1,\quad
		\int_{\RR^6} \frac{V(x)V(y)}{|x-y|^2}dxdy<(4\pi)^2.
	\end{align*}

	From \cite[III]{COSY2016},  the operator $L_S$ satisfies the  Stein-Tomas restriction-type property~\eqref{ST} for all $p\in[1,6/5)$.

	\medskip
\noindent	
	{{\rm \bf 3). Schr\"odinger operators on asymptotically conic manifolds.}}
	An asymptotically conic manifold is,
	by definition, the interior $M^\circ$ of a compact manifold $M$ with boundary $\partial M$. The metric $g$ is smooth and takes the explicit form
	$$
	g = \frac{dx^2}{x^4} + \frac{h(x)}{x^2}
	$$
	in a collar neighborhood near $\partial M$. Here $x$ denotes a smooth boundary defining function for $M$, while $h(x)$ represents a smooth one-parameter family of metrics defined on $\partial M$.
	Near $x=0$, $r = 1/x$ serves as a radial coordinate near infinity. As $r \to  \infty$, the metric $g$ is asymptotic to $\big(dr^2 + r^2 h(0)\big)$.
		In dimension $n\geq3$,  consider the Schr\"odinger operators on a non-trapping  asymptotically  conic  manifold $(M,g)$:
	$$L_g=-\Delta_g+V, \quad V\in x^3C^\infty(M).$$
	Assume that $L_g$ is a positive operator,  with   0   not a resonance or an eigenvalue of $L_g$.
	From \cite[Theorem~1.3]{GHS2013}, we know that the operator $L_g$ satisfies the restriction-type property~\eqref{ST} for all $p\in[1,2(n+1)/(n+3)]$.
	
	\bigskip
	
	\noindent
	{\bf Acknowledgments.}
	The authors were supported by the National Key
	R$\&$D Program of China 2022YFA1005700.  X. Lin was supported by NNSF of China 12601165.
	L. Yan was supported by NNSF of China 12571111.

\end{document}